\documentclass[11pt]{amsart}
\usepackage[T1]{fontenc}
\usepackage{lmodern}
\usepackage[a4paper,margin=28mm,top=25mm,bottom=26mm]{geometry}
\usepackage{amsmath,mathrsfs,amssymb,amsthm,mathtools,booktabs,tabularx,array,xcolor}
\usepackage[colorlinks=true,linkcolor=blue!45!black,citecolor=blue!45!black,urlcolor=blue!55!black,bookmarksnumbered=true]{hyperref}
\hypersetup{pdftitle={Quantitative Bounds for Graph Grothendieck Constants},pdfauthor={Jinsong Wu and Fulin Yang}}
\newtheorem{theorem}{Theorem}[section]
\newtheorem{lemma}[theorem]{Lemma}
\newtheorem{proposition}[theorem]{Proposition}
\newtheorem{corollary}[theorem]{Corollary}
\newtheorem{definition}[theorem]{Definition}
\theoremstyle{remark}
\newtheorem{remark}[theorem]{Remark}
\numberwithin{equation}{section}
\newtheorem*{ac}{Acknowledgements}
\title{Quantitative bounds for graph Grothendieck constants}

\author{Jinsong Wu}
\address{Jinsong Wu, Beijing Institute of Mathematical Sciences and Applications, Beijing 101408, China}
\email{wjs@bimsa.cn}

\author{Fulin Yang}
\address{Fulin Yang, Beijing Institute of Mathematical Sciences and Applications, Beijing 101408, China}
\address{Yau Mathematical Sciences Center, Tsinghua University, Beijing 100084, China}
\email{fulinyang@bimsa.cn}

\date{}

\begin{document}

\begin{abstract}
We construct families of triangle-free graphs and abelian Cayley graphs that give counterexamples to Alon's proposed logarithmic lower bound for the graph Grothendieck constant. We also identify sufficient structural conditions under which such a logarithmic bound does hold. Moreover, we establish a logarithmic lower bound and sharpen the general upper bound for the Grothendieck constant of an arbitrary finite simple graph. As applications, we obtain quantitative estimates for random and pseudorandom graphs and determine the sharp uniform bound for edge subdivisions.
\end{abstract}
\maketitle

\section{Introduction}

In 1953, Grothendieck proved a remarkable dimension-free inequality for matrices \cite{Grothendieck}, now known as the Grothendieck inequality.
From the point of view of graph theory, the Grothendieck inequality can be read as a statement about a weighted bipartite graph.
It is natural to ask how to bound the constant in the Grothendieck inequality for an arbitrary graph $\mathcal{G}$.

A clue came from a different problem.
In 1979, Lov\'asz introduced the theta number $\vartheta$ to study how much information a noisy channel can transmit without error \cite{Lovasz}.
For the complement $\overline{\mathcal{G}}$ of a graph, the theta number $\vartheta(\overline{\mathcal{G}})$ lies between the size of the largest clique $\omega(\mathcal{G})$ and the number $\chi(\mathcal{G})$ of colors needed to color the graph.
How far can it lie from the clique size?
In 1982, Juh\'asz showed that for a random graph in which each edge is kept with probability one half, theta is typically of order the square root of the number of vertices \cite{Juhasz}.
The largest clique has only logarithmic size.
In 1994, Alon constructed triangle-free graphs whose complements have arbitrarily large theta \cite{AlonRamsey}.
Here even the largest clique has just two vertices.

During the next decade, algorithms gave the comparison between signs and vectors a concrete purpose.
A vector optimum can be computed by semidefinite programming.
The problem is to round its solution to signs while retaining enough of its value.
Goemans and Williamson used a random hyperplane to do this for maximum cut \cite{GW}.
Karger, Motwani, and Sudan related vector colorings to theta \cite{KMS}, and Nesterov obtained a uniform rounding bound for positive semidefinite quadratic forms \cite{Nesterov}.
For more general quadratic forms, logarithmic losses appeared in upper estimates \cite{NRT,Megretski}.
Work on Gram matrices supplied examples of a growing gap \cite{KS}.
By 2004, Charikar and Wirth had given a logarithmic approximation for quadratic optimization with unrestricted edge weights \cite{CharikarWirth2004}.
How much of this loss could be forced by the graph itself?

In 2006, Alon, Makarychev, Makarychev, and Naor \cite{AMMN} initiated the study of the graph Grothendieck inequality.
They proved that on a complete graph $K_{n}$ it grows like the logarithm of the number $n$ of vertices.
A clique $\omega(\mathcal{G})$ therefore guarantees a gap on any graph, since one can set all weights outside the clique equal to zero.
For an upper bound, the authors used the logarithm of the theta number of the complement, $\log \vartheta(\overline{\mathcal{G}})$.
Theta also has a direct meaning here: reverse every edge weight and optimize over vectors again.
The largest possible factor of increase is exactly theta minus one \cite[Section~3]{AMMN}.

On perfect graphs the clique size and theta agree, so these estimates determine the order of growth.
On graphs with small cliques and large theta, they leave room for very different answers.
Alon, Makarychev, Makarychev, and Naor ended their paper by asking what lower bound theta alone could guarantee.
They also proposed a test case: the random graph obtained by tossing a fair coin for each edge.
On $n$ vertices the clique bound guarantees only a double logarithm, while the theta upper bound has order $\log n$.
They asked whether the larger of the two scales describes the actual gain \cite[Section~7]{AMMN}.\footnote{Two algorithmic developments of this period illustrate the distinction. Arora, Berger, Hazan, Kindler, and Safra constructed explicit instances with a growing gap \cite{ABHKS}. Alon and Naor used the uniform bilinear bound to approximate the cut norm \cite{AlonNaor2006}.}

Alon and Berger \cite{AB} show that, with probability tending to one, the graph Grothendieck constant $\kappa(\mathcal{G})$ has order $\log n$.
Thus deleting about half the edges at random shrinks the largest clique dramatically but leaves the gap of the same order as on the complete graph.
Their proof also gave a logarithmic lower bound for regular graphs whose nontrivial adjacency eigenvalues are small compared with the degree.

In a 2010 volume celebrating Lov\'asz, Alon returned to the lower-bound question.
He drew together three pieces of evidence.
The clique bound sufficed on perfect graphs.
Random graphs attained the logarithmic scale even with small cliques.
Certain pseudorandom graphs did so as well.
Alon asked explicitly whether a fixed positive multiple of the logarithm of theta is a lower bound for \emph{every} graph \cite[p.~355]{AlonTheta2010}.\footnote{Parallel work refined the underlying quadratic problems. Thus, Zhang and Ye treated complex variables ranging over the unit circle \cite{SZY}; Khot and O'Donnell gave essentially explicit examples of logarithmic real gaps \cite{KO}; and Huang and Zhang studied complex variables restricted to a finite set of phases \cite{HZ}.}

In 2011, Laurent and Varvitsiotis determined the constant for graphs with no complete five-vertex minor in terms of their girth \cite{LV}.
Two surveys appeared in 2012.
Pisier traced the analytic history of Grothendieck's theorem, and Khot and Naor surveyed its uses in combinatorial optimization \cite{Pisier,KhotNaor2012}.
In 2014, Bri\"et, de Oliveira Filho, and Vallentin published upper bounds that account for the dimension allowed to the vectors \cite{BOV}.
In 2020, Friedland and Lim showed that maximizing the absolute value of the quadratic score yields a dimension-independent symmetric inequality \cite{FL}.
Alon's question concerns the maximum of the signed score itself.
A large negative value can therefore coexist with a small positive optimum.

In this paper, we answer Alon's logarithmic question in the negative by constructing, for every integer $t\geq 3$, a triangle-free graph whose chromatic number and the theta number of its complement are both equal to $t$, while its graph Grothendieck constant is $o(\log t)$ (Theorem~\ref{thm:counterexample-ammn}). A second construction yields the same conclusion within the class of abelian Cayley graphs (Corollary~\ref{cor:abelian-cayley-counterexample}). On the positive side, we provide sufficient conditions under which the logarithmic lower bound in terms of the theta number does hold; these conditions cover many graph families (Theorem~\ref{thm:conditional-results}). Moreover, we establish a general lower bound and refined upper bounds for the graph Grothendieck constant of an arbitrary finite simple graph (Theorem~\ref{thm:graph-clipping-all}).

The theta number alone does not determine the leading asymptotic behavior of the graph Grothendieck constant. For the complete graph on $t$ vertices, the real graph Grothendieck constant is asymptotic to $\log t$. By contrast, replacing its vertices with sufficiently large independent sets produces complete multipartite graphs with the same theta number $t$ but with leading term $2\log t$. Moreover, $2\log t$ is the sharp leading term for the supremum over all graphs whose theta number is at most $t$ (Corollary~\ref{cor:theta-envelope}). The underlying scalar field also affects the leading asymptotics: for complete graphs, passing from the real constant to its complex counterpart changes the leading coefficient from $1$ to $\frac{1}{2}$ (Theorem~\ref{thm:graph-quantitative}).

For random graphs of fixed edge density, our lower and upper bounds have leading terms $\frac{2}{3}\log n$ and $\log n$, respectively, with probability tending to one (Theorem~\ref{thm:random-spectral-coefficients}).
For regular graphs, we determine the sharp leading coefficient in the spectral lower bound (Theorem~\ref{thm:random-spectral-coefficients}).
We also find the sharp uniform bound when every edge is replaced by a path of the same length, and compute the constant exactly for subdivisions of the complete graph on five vertices (Section~\ref{sec:subdivision}).

The paper is organized as follows.
In Section 2, we recall some notation about graphs and the Grothendieck inequality.
In Section 3, we present the counterexample to the logarithmic lower estimate.
In Section 4, we present sufficient conditions for the logarithmic theta bound to hold.
In Section 5, we characterize the bounds for the Grothendieck constants of complete graphs.
In Section 6, we present bounds for the graph Grothendieck constants.
In Section 7, we obtain applications to multipartite graphs and random and pseudorandom graphs.

\begin{ac}
J. Wu was supported by grants from Beijing Institute of Mathematical Sciences and Applications.
J.~Wu was supported by NSFC (Grant no. 12371124).  
Fulin Yang was supported by NSFC (Grant no. 12601240)
\end{ac}

\section{Preliminaries}\label{sec:preliminaries}

\subsection{Graphs and strict vector colorings}\label{sec:graph-prelim}

Let $\mathcal{G}=(V,E)$ be a finite simple graph. We write
$\omega(\mathcal{G})$ for the largest clique size and
$\chi(\mathcal{G})$ for the least number of colors in a proper coloring.
The complement $\overline{\mathcal{G}}$ has edge set consisting of
pairs of distinct vertices that are nonadjacent in $\mathcal{G}$.
Write $\theta=\vartheta(\overline{\mathcal{G}})$, where $\vartheta$
is the Lov\'asz theta function \cite{Lovasz}.
The girth $g$ of a graph $\mathcal{G}$ is the length of a shortest cycle.
A forest has girth $\infty$.

For a graph with at least one edge, the strict vector coloring
characterization \cite{KMS,AMMN} identifies $\theta$ with the
least real $q\geq 2$ for which there are real unit vectors $z_{u}$
satisfying
\begin{align*} \langle z_{u},z_{v}\rangle=-\frac{1}{q-1}
 \qquad(\{u,v\}\in E).
\end{align*}
These vectors may be taken in $\mathbb{R}^{|V|}$, since their Gram
matrix has rank at most $|V|$. Compactness of the set of Gram
matrices ensures attainment. On a clique of size $a$, the squared norm of the sum of its $a$ vectors equals $\displaystyle a[1-\frac{a-1}{q-1}]$.
This gives $q\geq a$. 
A proper coloring with $b$ colors gives such vectors by assigning the $b$ vertices of a regular simplex to the colors. 
Hence
\begin{align*} \omega(\mathcal{G})\leq \vartheta(\overline{\mathcal{G}})
       \leq\chi(\mathcal{G}).
\end{align*}

\subsection{The Grothendieck inequalities}

For a finite $r\times s$ matrix $A$ over $\mathbb{K}=\mathbb{R}$
or $\mathbb{C}$, let
\begin{align*}
 \mathscr{S}(A)=\sup_{|z_{i}|,|w_{j}|\leq1}\Big|\sum_{i,j} A_{ij}z_{i}\overline{w_{j}}\Big|,\qquad
 \mathscr{V}(A)=\sup_{\|x_{i}\|,\|y_{j}\|\leq1}\Big|\sum_{i,j} A_{ij}\langle x_{i},y_{j}\rangle\Big|.
\end{align*}
The inner product is linear in its first variable. In the scalar
problem separate convexity allows the variables to be taken on the
boundary of the unit interval or disc. In the vector problem the
Gram matrix permits restriction to dimension $r+s$, and adding
orthogonal components gives unit vectors with the same pairings
$\langle x_{i},y_{j}\rangle$. The Grothendieck constant is
\begin{align*} K_{G}^{\mathbb{K}}=\sup_{A\ne0}\frac{\mathscr{V}(A)}{\mathscr{S}(A)}.
\end{align*}
Grothendieck's theorem gives $K_{G}^{\mathbb{K}}<\infty$ \cite{Pisier}.

Let $\mathcal{G}=(V,E)$ be a finite simple graph with at least one edge.
Each sum below counts an unordered edge once. For $w\in\mathbb{R}^{E}$, set
\begin{align*} \mathscr{I}_{\mathcal{G}}(w)=\max_{\varepsilon_{u}=\pm1}
          \sum_{uv\in E}w_{uv}\varepsilon_{u}\varepsilon_{v},
 \qquad
 \mathscr{V}_{\mathcal{G}}(w)=\max_{\|x_{u}\|=1}
          \sum_{uv\in E}w_{uv}\langle x_{u},x_{v}\rangle .
\end{align*}
Here the vectors are real. Their Gram matrices form a compact set of
positive semidefinite matrices with unit diagonal, so the vector maximum
is attained. For nonzero $w$, the sign objective has mean zero and variance
$\displaystyle \sum_{uv\in E}w_{uv}^{2}>0$ under independent fair signs. In particular its
maximum is positive, and the one-sided graph constant is
\begin{align*} \kappa(\mathcal{G})=\sup_{w\ne0}
         \frac{\mathscr{V}_{\mathcal{G}}(w)}{\mathscr{I}_{\mathcal{G}}(w)}.
\end{align*}
A single sign is used at each vertex. On a bipartite graph the two parts
supply the two independent sign families of the real bilinear inequality.
Flipping all signs or vectors in one part reverses the objective, so taking
absolute values gives the same maximum. Therefore
$\displaystyle \sup_{m,n}\kappa(K_{m,n})=K_{G}^{\mathbb{R}}$. Extending weights by zero also shows that $\kappa$ is monotone under taking subgraphs. 
Alon, Makarychev, Makarychev and Naor proved \cite{AMMN}
\begin{align*} c\log\omega(\mathcal{G})\ \leq\ \kappa(\mathcal{G}) \leq\ C\log\vartheta(\overline{\mathcal{G}})
\end{align*}
for absolute $c,C>0$. In particular $\kappa(K_{n})=\Theta(\log{n})$. All logarithms are natural.

There is also a complex one-sided graph constant. Let
$A=(A_{uv})_{u,v\in V}$ be a nonzero Hermitian matrix such that
$A_{uu}=0$ and $A_{uv}=0$ whenever $\{u,v\}\notin E$. Define
\begin{align*}
 \mathscr{I}_{\mathcal{G}}^{\mathbb{C}}(A)=\max_{|z_{u}|=1}z^{*}Az\quad\mbox{and}\quad
 \mathscr{V}_{\mathcal{G}}^{\mathbb{C}}(A)=\max\{\operatorname{tr}(AX):X\succeq0,\ X_{uu}=1\},
\end{align*}
and set
\begin{align*}
 \kappa_{\mathbb{C}}(\mathcal{G})
 =\sup_{A\ne0}
 \frac{\mathscr{V}_{\mathcal{G}}^{\mathbb{C}}(A)}
 {\mathscr{I}_{\mathcal{G}}^{\mathbb{C}}(A)},
\end{align*}
where the supremum is over the Hermitian matrices described above.
Both objectives are real. If the coordinates of $z$ are independent
uniform phases, then
\begin{align*}
 \mathbb{E}(z^{*}Az)=0,\qquad
 \mathbb{E}\bigl[(z^{*}Az)^{2}\bigr]
 =\sum_{u\ne v}|A_{uv}|^{2}>0.
\end{align*}
Consequently the scalar maximum is positive. Extending a Hermitian
edge matrix by zero shows that $\kappa_{\mathbb{C}}$ is monotone under
taking subgraphs. With the notation of Section~\ref{sec:upper-estimates},
\begin{align*}
 \kappa_{\mathbb{C}}(K_{n})=K_{\mathbb{C}}(n).
\end{align*}
Thus the complexification used here allows Hermitian complex edge
weights. If one kept the edge weights real and complexified only the
phases and vector assignments, the resulting quantity would be a
different graph parameter and would not coincide automatically with
$K_{\mathbb{C}}(n)$ on complete graphs.

\section{A counterexample to the logarithmic lower estimate}
\label{sec:counterexample-ammn}
Alon, Makarychev, Makarychev and Naor asked how large a lower bound
for $\kappa(\mathcal{G})$ one can deduce from $\vartheta(\overline{\mathcal{G}})$
alone \cite[Section~7]{AMMN}. Alon explicitly asked whether one can
take $c\log\vartheta(\overline{\mathcal{G}})$ with an absolute $c>0$
\cite{AlonTheta2010}. We disprove this logarithmic estimate.
Whether some lower bound tending to infinity holds is a separate question. 

For an edge weighting $w$ and an integer $r\geq1$, define
\begin{align*}
 \mathscr{V}^{(r)}_{\mathcal{G}}(w)
 =\max_{\substack{u_{v}\in\mathbb{R}^{r},\ \|u_{v}\|_{2}=1\\v\in V}}
   \sum_{\{v,v'\}\in E}w_{vv'}\langle u_{v},u_{v'}\rangle.
\end{align*}
Thus $\mathscr{V}^{(1)}_{\mathcal{G}}(w)=
\mathscr{I}_{\mathcal{G}}(w)$ and
$\mathscr{V}^{(|V|)}_{\mathcal{G}}(w)=
\mathscr{V}_{\mathcal{G}}(w)$.

Fix $m\geq3$, and set
\begin{align*}
 s=\lceil\log m\rceil+3,\qquad D=s^{4},\qquad k=s^{3}.
\end{align*}
Let $\mathcal{P}_{m}$ be the set of all maps
$h:\{1,\ldots,m\}\to\{1,2,3\}$. The vertices of $G_{m}$ are
\begin{align*}
 (i,x,z),\qquad
 i\in\{1,\ldots,m\},\quad
 x=(x_{h})_{h\in\mathcal{P}_{m}}
   \in\big(\{0,1\}^{7}\big)^{\mathcal{P}_{m}},\quad
 z\in\{0,1\}^{D}.
\end{align*}
Two vertices $(i,x,z)$ and $(j,y,w)$ are adjacent if $i\neq j$, the
words $z,w$ agree in at most $k$ positions, and, for every
$h\in\mathcal{P}_{m}$,
\begin{align*}
 h(i)=h(j)\Longrightarrow x_{h}=y_{h}\quad\mbox{and}\quad
 h(i)\neq h(j)\Longrightarrow d_{\mathrm{H}}(x_{h},y_{h})\in\{5,6,7\}.
\end{align*}
Here $d_{\mathrm{H}}$ denotes Hamming distance. The first coordinate gives a proper $m$-coloring. The graph is
triangle-free. Indeed, in a triangle the three colors would be
distinct. Choose $h$ taking three distinct values on them. Three
seven-bit words have at least seven agreements in total over their
three pairs, whereas the required distances allow at most six.

The last cube also controls the odd girth. On an odd cycle of length
$\ell$, each of its $D$ binary coordinates must agree at the ends of at
least one edge. Each edge has at most $k$ such agreements, hence
$\ell k\geq D$ and $\ell\geq s$. In particular the odd girth tends to
infinity with $m$.

\begin{theorem}\label{thm:counterexample-ammn}
Let $\displaystyle \alpha=\frac{\log(\frac{621}{211})}{\log 3}$. For every
$m\geq3$ the triangle-free graph $G_{m}$ satisfies that
\begin{align*}
 \vartheta(\overline{G_{m}})=\chi(G_{m})=m,\qquad
 \kappa(G_{m})\leq8\big(12\log(8m)\big)^{\alpha}.
\end{align*}
In particular, $\alpha<1$ and
\begin{align*}
 \lim_{m\to\infty}
 \frac{\kappa(G_{m})}{\log\vartheta(\overline{G_{m}})}=0.
\end{align*}
\end{theorem}

\subsection{Exact sign correlations in three dimensions}

\begin{lemma}\label{lem:ternary-rank-three}
Suppose that the vertices of a graph have proper colors $i(v)$.
Assume that there are random ternary values $h(i)$ and random signs
$F_{v}$ such that on every edge $vw$ the types
$h(i(v)),h(i(w))$ are independent and uniform. Conditional on $h$,
suppose that the signs have mean zero and
\begin{align*}
 \mathbb{E}(F_{v}F_{w}\mid h)
 =\begin{cases}
 1,&h(i(v))=h(i(w)),\\
 -a,&h(i(v))\neq h(i(w)).
 \end{cases}
\end{align*}
Then every family of unit vectors $u_{v}\in\mathbb{R}^{3}$ admits
jointly distributed signs $\sigma_{v}$ satisfying
\begin{align*}
 \mathbb{E}(\sigma_{v}\sigma_{w})
 =\frac{8+3a}{27}\langle u_{v},u_{w}\rangle,
 \qquad vw\in E.
\end{align*}
\end{lemma}

\begin{proof}
Let $q_{1},q_{2},q_{3}$ be planar unit vectors with pairwise inner
products $-\frac{1}{2}$. They satisfy that
\begin{align*}
 \sum_{r=1}^{3}q_{r}=0,\qquad
 \sum_{r=1}^{3}q_{r}q_{r}^{\mathsf{T}}=\frac{3}{2}I_{2},\qquad
 \sum_{r=1}^{3}|\langle q_{r},y\rangle|\leq2\|y\|_{2}.
\end{align*}
For the last inequality, maximize $\langle\sum_{r}\varepsilon_{r}q_{r},y\rangle$
over signs. A signed sum of the three $q_{r}$ is either zero or $\pm2q_{j}$.
For a unit vector $u=(t,y)\in\mathbb{R}\oplus\mathbb{R}^{2}$, define
\begin{align*}
b_{r}(u)=\langle q_{r},y\rangle,
\end{align*}
and
\begin{align*}
d(u)=\frac{1}{3}\sum_{r=1}^{3}(1-|b_{r}(u)|),\quad
 a_{r}(u)=\frac{\sqrt{5}\,t}{3d(u)}(1-|b_{r}(u)|).
\end{align*}
Then $d(u)\geq\frac{1}{3}$, and
\begin{align*}
 \frac{\sqrt{5}}{3}|t|
 +\frac{1}{3}\sum_{r=1}^{3}|b_{r}(u)|
 \leq\frac{\sqrt{5}}{3}|t|+\frac{2}{3}\|y\|_{2}
 \leq1.
\end{align*}
Consequently $|a_{r}(u)|+|b_{r}(u)|\leq1$ and
\begin{align*}
 \frac{1}{3}\sum_{r=1}^{3}a_{r}(u)=\frac{\sqrt{5}}{3}t.
\end{align*}
Conditional on $h$ and all the signs $F_{v}$, sample the signs
$\sigma_{v}$ independently with conditional means
\begin{align*}
 a_{h(i(v))}(u_{v})+b_{h(i(v))}(u_{v})F_{v}.
\end{align*}
These numbers belong to $[-1,1]$. On a fixed edge, write its vectors
as $(t,y)$ and $(t',y')$. The mixed terms vanish. If $T_{rr}=1$ and
$T_{rl}=-a$ for $r\neq l$, independence and uniformity of the two types give that
\begin{align*}
 \mathbb{E}(\sigma_{v}\sigma_{w})
 =\frac{5}{9}tt'+\frac{1}{9}\sum_{r,l=1}^{3}T_{rl}\langle q_{r},y\rangle\langle q_{l},y'\rangle
 =\frac{5}{9}tt'+\frac{1+a}{6}\langle y,y'\rangle.
\end{align*}
Apply a common uniformly random cyclic permutation to the three input
coordinates before the construction. Each coordinate is axial with
probability $\frac{1}{3}$ and belongs to the planar pair with probability $\displaystyle \frac{2}{3}$. 
The resulting coefficient is $\displaystyle \frac{1}{3}\left(\frac{5}{9}+\frac{2(1+a)}{6}\right)=\frac{8+3a}{27}.$

\end{proof}

For $G_{m}$ choose $h$ uniformly from $\mathcal{P}_{m}$. Independently
choose $|J|=1,4,7$ with probabilities
$\displaystyle \frac{14}{23},\frac{7}{23},\frac{2}{23}$, respectively,
and then choose $J\subseteq\{1,\ldots,7\}$ uniformly at the prescribed size. 
With an independent common fair sign $\xi$, set
\begin{align*}
 F_{(i,x,z)}=\xi(-1)^{\sum_{b\in J}(x_{h})_{b}}.
\end{align*}
For equal types on an edge the two local words coincide. For unequal types, the expected products at the possible distances are as follows.
The entry in row $d$ and column $j$ is
$\binom{7}{j}^{-1} \sum_{l}(-1)^{l}\binom{d}{l}\binom{7-d}{j-l}.$
\begin{align*}
 \begin{array}{c|rrr|c}
 d & j=1 & j=4 & j=7 & \text{weighted mean}\\ \hline
 5 & -\frac{3}{7} & -\frac{1}{7} & -1 & -\frac{9}{23}\\
 6 & -\frac{5}{7} & -\frac{1}{7} &  1 & -\frac{9}{23}\\
 7 & -1   &  1   & -1 & -\frac{9}{23}
 \end{array}
\end{align*}
Lemma~\ref{lem:ternary-rank-three} applies with $\displaystyle a=\frac{9}{23}$. 
Its correlation coefficient is $\displaystyle \beta=\frac{211}{621}>\frac{1}{3}.$

\subsection{Rank iteration and the logarithmic cutoff}

\begin{lemma}\label{lem:rank-iteration}
Let $\mathcal{G}$ be a graph with an edge and a proper coloring with $m$ colors. Suppose that every assignment of
unit three-dimensional vectors admits random signs whose edge
correlations are exactly $\beta$ times the prescribed inner products,
where $\frac{1}{3}<\beta\leq1$. Then, with $\gamma=\frac{\log(\frac{1}{\beta})}{\log3},$
one has
\begin{align*}
 \kappa(\mathcal{G})
 \leq8\big(12\log(8m)\big)^{\gamma}.
\end{align*}
\end{lemma}

\begin{proof}
Split every unit vector in $\mathbb{R}^{3r}$ into $r$ consecutive
three-dimensional blocks. Normalize each nonzero block, replacing a zero
block temporarily by any unit vector. Apply the
three-dimensional rounding separately to every block, and multiply
the resulting sign by the original block length. The resulting
$r$-dimensional vector has norm one at every vertex. For every edge
weighting $w$, taking expectations gives that
\begin{align}
 \mathscr{V}^{(3r)}_{\mathcal{G}}(w)
 \leq\beta^{-1}\mathscr{V}^{(r)}_{\mathcal{G}}(w).
 \label{eq:rank-three-iteration}
\end{align}

We reduce the unrestricted vector dimension to order $\log m$.
Tensoring vectors maximizing the form for $-w$ with regular simplex
vectors assigned to the $m$ color classes gives that
\begin{align*}
 \mathscr{V}_{\mathcal{G}}(-w)
 \leq(m-1)\mathscr{V}_{\mathcal{G}}(w).
\end{align*}
Write $\displaystyle Q_{w}(x)=\sum_{\{u,v\}\in E}w_{uv}\langle x_{u},x_{v}\rangle$
and let $B_{w}$ be its symmetric polarization. For families in any real Hilbert space, define $\|x\|_{\max}=\max_{v}\|x_{v}\|$. 
If both families have
$\|\cdot\|_{\max}\leq1$, so do $\displaystyle \frac{x+y}{2}$ and
$\displaystyle \frac{x-y}{2}$. 
Each argument of $Q_{w}$ may range over a unit ball since the objective is affine in that argument. 
The finitely many vectors span a finite-dimensional space.
Thus
\begin{align*}
 B_{w}(x,y)=Q_{w}\left(\frac{x+y}{2}\right)
 -Q_{w}\left(\frac{x-y}{2}\right)
 \ \leq\ \mathscr{V}_{\mathcal{G}}(w)+\mathscr{V}_{\mathcal{G}}(-w).
\end{align*}
Replacing $y$ by $-y$ and rescaling gives that
\begin{align*}
 |B_{w}(x,y)|\leq m\mathscr{V}_{\mathcal{G}}(w)
       \|x\|_{\max}\|y\|_{\max}.
\end{align*}

Let $r$ be the least power of three with $r\geq4\log(8m)$. Project
vectors maximizing $\mathscr{V}_{\mathcal{G}}(w)$ onto $r$
independent standard Gaussian directions and divide by $\sqrt{r}$.
Denote the resulting random vectors by $g_{v}$. Their expected inner
products are the original inner products and
$\mathbb{E}\|g_{v}\|_{2}^{2}=1$. Radially truncate them at norm two,
obtaining $p_{v}$. If $R^{2}$ has distribution
$\frac{\chi_{r}^{2}}{r}$, then the exponential moment estimate gives that
for $t\geq0$,
\begin{align*}
 \mathbb{P}(R>1+t)
 \leq\exp\left(
 -\frac{r}{2}\big((1+t)^{2}-1-2\log(1+t)\big)
 \right)
 \leq e^{-\frac{rt^{2}}{2}}.
\end{align*}
Consequently
\begin{align*}
 \mathbb{E}(R-2)_{+}^{2}\leq\frac{2}{r}e^{-\frac{r}{2}},
 \qquad
 \|p_{v}-g_{v}\|_{L^{2}}\leq2e^{-\frac{r}{4}}.
\end{align*}
Use the polarized bound in $L^{2}(\Omega;\mathbb{R}^{r})$, whose inner
product takes expectations. In this space both $g$ and $p$ have
$\|\cdot\|_{\max}\leq1$. Expanding
$Q_{w}(g)-Q_{w}(p)=B_{w}(g-p,g)+B_{w}(p,g-p)$ shows that the truncation changes
the expected objective by at most
\begin{align*}
 4me^{-\frac{r}{4}}\mathscr{V}_{\mathcal{G}}(w)
 \leq\frac{1}{2}\mathscr{V}_{\mathcal{G}}(w).
\end{align*}
Pointwise, the truncated vectors give at most
$4\mathscr{V}^{(r)}_{\mathcal{G}}(w)$. A separately affine
zero-diagonal form has the same maximum on products of unit balls and
unit spheres. Hence
\begin{align*}
 \mathscr{V}_{\mathcal{G}}(w)
 \leq8\mathscr{V}^{(r)}_{\mathcal{G}}(w).
\end{align*}
Bri\"et, de Oliveira Filho and Vallentin proved the corresponding rank
reduction with absolute implicit constants in terms of
$\log\vartheta(\overline{\mathcal{G}})$ \cite[Theorem~5.1]{BOV}.

Iterating \eqref{eq:rank-three-iteration} down to dimension one and
using $r<12\log(8m)$ proves
\begin{align*}
 \mathscr{V}_{\mathcal{G}}(w)
 \leq8\big(12\log(8m)\big)^{\gamma}
 \mathscr{I}_{\mathcal{G}}(w).
\end{align*}
\end{proof}

\subsection{The Lov\'asz certificate}
We need a lower certificate that permits signed matrix entries.
Suppose $Z\succeq0$ has unit diagonal, vanishes at distinct nonadjacent
vertices of $\mathcal{G}$, and has constant row sum $m$.
If $C$ is the Gram matrix of a strict vector $q$-coloring and $N$ is the
number of vertices, then
\begin{align*}
 0\leq\operatorname{tr}(ZC)
 = N-\frac{1}{q-1}\sum_{u\ne v} Z_{uv}
 = N\left(1-\frac{m-1}{q-1}\right).
\end{align*}
Consequently $\vartheta(\overline{\mathcal{G}})\geq m$.
This is the trace-one lower certificate in the theta program \cite{Lovasz}, with $\displaystyle \frac{Z}{N}$ as the feasible matrix.

On seven-bit words let $S_{j}$ be the stochastic matrix which flips a uniformly chosen set of exactly $j$ bits, and set
\begin{align*}
 W=\frac{3S_{5}+S_{6}}{4}.
\end{align*}
On the Walsh character $x\mapsto(-1)^{\sum_{b\in A}x_{b}}$ of degree
$|A|=d$, the eigenvalue of $S_{j}$ is
$\displaystyle \binom7j^{-1}\sum_{l}(-1)^{l}\binom dl\binom{7-d}{j-l}$.
Consequently the eigenvalues of $W$ in degrees $0,\ldots,7$ are
\begin{align*}
 1,\quad-\frac{1}{2},\quad\frac{1}{7},\quad\frac{1}{14},\quad
 -\frac{1}{7},\quad\frac{1}{14},\quad\frac{1}{7},\quad-\frac{1}{2}.
\end{align*}
Let $Y$ be the three-by-three block matrix with identity diagonal
blocks and off-diagonal blocks $W$. For every eigenvalue $\lambda$ of
$W$, the corresponding eigenvalues of $Y$ are $1+2\lambda$ and
$1-\lambda$. Hence $Y$ is positive semidefinite.

Take the principal submatrix $X$ of
$Y^{\otimes|\mathcal{P}_{m}|}$ indexed by $\big((h(i),x_{h})\big)_{h\in\mathcal{P}_{m}},$
over all colors $i$ and local word lists $x$. These indices are distinct
because the maps $h$ separate colors. The $(i,j)$ color block of $X$ is the
tensor product, over $h$, of $I$ when $h(i)=h(j)$ and $W$ otherwise.
Its diagonal color blocks are identity matrices. Every off-diagonal block is
nonnegative, has all row and column sums equal to one, and is supported
on locally compatible pairs. Therefore
\begin{align*}
 X\mathbf{1}=m\mathbf{1},\qquad 0\preceq X\preceq mI.
\end{align*}

It remains to impose the near-antipodal condition on the last cube.
Let $P$ be the lazy walk on $\{0,1\}^{D}$ which stays in place with
probability $\frac{1}{2}$ and otherwise flips a uniformly chosen bit.
Let $R_{0}$ be the antipodal permutation, set
$\eta=1-\frac{1}{D}$, and let
$T_{k}$ be the Chebyshev polynomial of degree $k$. Define
\begin{align*}
 W'=R_{0}\frac{T_{k}(\frac{2P}{\eta}-I)}
 {T_{k}(\frac{2}{\eta}-1)},\qquad
 J_{0}=2^{-D}\mathbf{1}\mathbf{1}^{\mathsf{T}}.
\end{align*}
The antipodal permutation commutes with $P$, so $W'$ is symmetric.
Both $R_{0}$ and the normalized polynomial fix the constant functions. Since a polynomial of degree
$k$ in $P$ propagates by at most $k$ bit flips, $W'$ is supported on
pairs which agree in at most $k$ coordinates. On the orthogonal
complement of the constants, the spectrum of $P$ belongs to
$[0,\eta]$. The estimate $|T_{k}(t)|\leq1$ on $[-1,1]$ and
\begin{align*}
 \operatorname{arcosh}\left(\frac{D+1}{D-1}\right)
 =2\operatorname{arctanh}\left(\frac{1}{\sqrt{D}}\right)
 \geq\frac{2}{\sqrt{D}}
\end{align*}
give that
\begin{align*}
 \|W'-J_{0}\|_{2\to2}
 \leq2e^{-\frac{2k}{\sqrt{D}}}=2e^{-2s}<\frac{1}{m-1}.
\end{align*}

\begin{proof}[Proof of Theorem~\ref{thm:counterexample-ammn}]
Set
\begin{align*}
 Z=I+(X-I)\otimes W'.
\end{align*}
This matrix has unit diagonal and vanishes on every distinct nonedge
of $G_{m}$. On constants in the last cube it acts as $X$. On the
orthogonal complement its eigenvalues have the form
\begin{align*}
 1+(\lambda-1)\mu,\qquad
 0\leq\lambda\leq m,\qquad
 |\mu|<\frac{1}{m-1}.
\end{align*}
They are nonnegative, so $Z\succeq0$. Its constant eigenvector has
eigenvalue $m$, proving
$\vartheta(\overline{G_{m}})\geq m$. The coloring by the first
coordinate gives
$\vartheta(\overline{G_{m}})\leq\chi(G_{m})\leq m$.

The sign construction preceding Lemma~\ref{lem:rank-iteration} gives
$\displaystyle \beta=\frac{211}{621}$. 
Applying that lemma gives that
\begin{align*}
 \kappa(G_{m})
 \leq8\big(12\log(8m)\big)^{
 \frac{\log(\frac{621}{211})}{\log3}}.
\end{align*}
Since $\displaystyle \frac{621}{211}<3$, the exponent is strictly smaller than one,
and the
asserted limit follows.
\end{proof}

\subsection{An abelian Cayley construction}

The next construction gives a smaller exponent on abelian Cayley graphs. Let
$n\geq1$, let $L=\mathbb{F}_{3}^{n}$ and $m=3^{n}$, and let $E_{8}$
be the additive group of even-weight binary words of length eight.
On the Abelian group
\begin{align*}
 \Gamma_{m}=L\times E_{8}^{L\setminus\{0\}}
\end{align*}
define a Cayley graph $F_{m}$ whose connection set consists of
$(t,(y_{a})_{a\neq0})$ with $t\neq0$ and
\begin{align*}
 y_{a}=0\quad\text{if }a\cdot t=0,\qquad
 |y_{a}|=6\quad\text{if }a\cdot t\neq0.
\end{align*}

\begin{corollary}\label{cor:abelian-cayley-counterexample}
For $m=3^{n}$, one has
\begin{align*}
 \vartheta(\overline{F_{m}})=m,\qquad
 \kappa(F_{m})
 \leq8\big(12\log(8m)\big)^{
 \frac{\log(\frac{54}{19})}{\log3}}.
\end{align*}
In particular, $F_{m}$ is a regular vertex-transitive counterexample
to the logarithmic lower estimate.
\end{corollary}

\begin{proof}
Let $P_{F}$ be the normalized adjacency matrix. For every nonzero color
difference $t$, exactly $\displaystyle \frac{2m}{3}$ nonzero $a\in L$ satisfy $a\cdot t\ne0$.
Hence each such color difference occurs in precisely
$\displaystyle \binom86^{\frac{2m}{3}}$ neighbors of a vertex.
A random neighbor first chooses
$t\ne0$ uniformly, and then chooses the required weight-six increments
independently. An eight-bit word of weight six is the complement of a
uniform pair of coordinates. On a Walsh character of degree $j$, this
gives that the eigenvalue is
\begin{align*}
 \lambda_{j}=(-1)^{j}\frac{(8-2j)^{2}-8}{56},
 \qquad 0\leq j\leq8.
\end{align*}
All these numbers lie in $[-\frac{1}{2},1]$. Every character of $E_{8}$
is the
restriction of an eight-bit Walsh character, and the complementary
choices of degrees $j$ and $8-j$ give the same eigenvalue.
Fix one character in every binary factor, and let $b_{a}$ be its
weight-six eigenvalue. On their product Fourier subspace the $(i,j)$
entry of the remaining color matrix of $I+(m-1)P_{F}$ is
$\displaystyle \prod_{a\ne0} k_{b_{a}}(a\cdot(j-i))$, where
\begin{align*}
 k_{b}(0)=1,\qquad k_{b}(1)=k_{b}(2)=b,\qquad -\frac{1}{2}\leq b\leq1.
\end{align*}
The three Fourier coefficients of $k_{b}$ are
$\displaystyle \frac{1+2b}{3},\frac{1-b}{3},\frac{1-b}{3}$, and hence are
nonnegative. 
Each factor therefore gives a positive semidefinite matrix indexed by colors.
Their entrywise product is positive semidefinite by the Schur
product theorem. The product Fourier subspaces exhaust the space, so
$I+(m-1)P_{F}\succeq0$. It has unit diagonal, is supported on the
diagonal and the edges, and has constant eigenvalue $m$. The coloring
by $L$ gives that
\begin{align*}
 \vartheta(\overline{F_{m}})=m.
\end{align*}

Choose $a\in L$ and $b\in\mathbb{F}_{3}$ independently and uniformly,
and mark color $i$ by $a\cdot i+b$. The marks at the endpoints of an
edge are independent and uniform since $a\cdot(i-j)$ is uniform for
distinct $i,j$ and $b$ is uniform independently. Choose a common bit
position $B$ uniformly in $\{1,\ldots,8\}$ and a common independent
fair sign $\xi$. At vertex $(i,x)$ take the sign $\xi(-1)^{(x_{a})_{B}}$,
with $x_{0}$ defined to be the zero word. Equal marks give sign product one.
Distinct marks correspond to words at distance six and hence give
expected product $1-2(\frac{6}{8})=-\frac{1}{2}$.
Lemma~\ref{lem:ternary-rank-three}
applies with $a=\frac{1}{2}$ and gives coefficient $\displaystyle \frac{19}{54}$.
Lemma~\ref{lem:rank-iteration} completes the proof.
\end{proof}

\section{Conditional logarithmic lower estimates}
\label{sec:conditional-ammn}

We give sufficient conditions under which the AMMN upper bound
$\kappa(\mathcal{G})\leq C\log\vartheta(\overline{\mathcal{G}})$
has the correct order. Throughout this section each graph is finite,
simple, and contains an edge. Write $t(\mathcal{G})=\vartheta(\overline{\mathcal{G}})$.
For a graph $H$, the edge-correlation polytope is
\begin{align*}
 \operatorname{Cut}_{E}(H)=
 \operatorname{conv}\{(\varepsilon_{v}\varepsilon_{w})_{vw\in E(H)}
                     :\varepsilon\in\{-1,1\}^{V(H)}\}.
\end{align*}
A point belongs to this polytope exactly when it is the vector of edge
correlations of a jointly distributed family of signs. Its support
function at $w$ is $\mathscr{I}_{H}(w)$. This identifies the graph
constant with a dilation factor between the edge projection of the
elliptope and the edge-correlation polytope \cite{LV}.

For each $d\geq1$, fix a Euclidean $\frac{1}{2}$-net
$\mathcal{U}_{d}=\{u_{1}^{(d)},\ldots,u_{M_{d}}^{(d)}\}$ of $S^{d-1}$
containing the standard basis, with $M_{d}\leq 5^{d}+d$.
Indeed, the disjoint open balls of radius $\frac{1}{4}$ around a
maximal $\frac{1}{2}$-separated subset of the sphere lie in the ball
of radius $\frac{5}{4}$.
The volume bound gives at most $5^{d}$ centers, and one may adjoin the
basis to this net.

\begin{definition}\label{def:logarithmic-conditions}
Let $\mathcal{F}$ be a family of graphs. We consider the following
conditions, with constants independent of $\mathcal{G}\in\mathcal{F}$.
\begin{enumerate}
\item\label{item:euclidean-core-condition} There exist $a,L>0$ such that each $\mathcal{G}\in\mathcal{F}$
contains a subgraph $H$ with a labeling
$\ell:V(H)\to\{1,\ldots,M_{d}\}$ for some integer $d$ satisfying $d\geq a\log t(\mathcal{G})$ and
\begin{align*}
\frac{L}{d}\big(\langle u_{\ell(v)}^{(d)},u_{\ell(w)}^{(d)}\rangle \big)_{vw\in E(H)}\notin\operatorname{Cut}_{E}(H).
\end{align*}
\item\label{item:transmission-condition} There exist $\eta>0$ and $C_{0}\geq1$ such that every
$\mathcal{G}\in\mathcal{F}$ contains a subgraph $H$ satisfying at least
one of the following conditions, with $t=t(\mathcal{G})$.
\begin{enumerate}
\item\label{item:global-polynomial-transmission} $H$ is $D$-regular on $N$ vertices, $D>0$, and
\begin{align*}
 \|P-J\|_{2\to2}\leq C_{0}t^{-\eta},\qquad
 P=D^{-1}A_{H},\quad J=N^{-1}\mathbf{1}\mathbf{1}^{\mathsf{T}}.
\end{align*}
\item\label{item:fiber-polynomial-transmission} $V(H)$ has a partition into $q\geq t^{\eta}$ parts
$V_{1},\ldots,V_{q}$ of equal size $r$. For each $i<j$ there is
a positive-degree biregular bipartite subgraph between $V_{i}$ and $V_{j}$.
Let $T_{ij}$ be its adjacency matrix divided by its degree, regarded
as an operator from $L^{2}(V_{j})$ to $L^{2}(V_{i})$ with uniform probability
measures. Set $T_{ji}=T_{ij}^{*}$ and
$J_{ij}f=(r^{-1}\sum_{v\in V_{j}}f(v))\mathbf{1}_{V_{i}}$. We require
\begin{align*}
 \rho_{\mathrm{fib}}:=
 \max_{i\ne j}\|T_{ij}-J_{ij}\|_{2\to2}\leq\frac{C_{0}}{q}.
\end{align*}
\end{enumerate}
\end{enumerate}
\end{definition}

\begin{lemma}\label{lem:euclidean-core-lower}
If a subgraph $H\subseteq\mathcal{G}$ satisfies
condition~\ref{item:euclidean-core-condition} of
Definition~\ref{def:logarithmic-conditions}, then
$\displaystyle \kappa(\mathcal{G})>\frac{d}{L}$.
\end{lemma}
\begin{proof}
Denote the vector of edge inner products in
condition~\ref{item:euclidean-core-condition} of
Definition~\ref{def:logarithmic-conditions} by $x$. Separation from the
compact convex polytope gives a weighting $w$ with
$\frac{L}{d}\langle w,x\rangle>\mathscr{I}_{H}(w)$.
Since $\mathscr{V}_{H}(w)\geq\langle w,x\rangle$ and $\mathscr{I}_{H}(w)>0$,
the claim follows by subgraph monotonicity. This argument applies to
any prescribed unit vectors. The fixed nets merely specify a finite
list of admissible labels in each dimension.
\end{proof}

\begin{lemma}\label{lem:global-spectral-transmission}
Let $H$ be a $D$-regular graph on $N$ vertices, with $D>0$,
and set $\rho=\|D^{-1}A_{H}-J\|_{2\to2}$. For an absolute $c>0$,
\begin{align*}
 \kappa(H)\geq c\big(1+\log(\frac{1}{\rho})\big).
\end{align*}
\end{lemma}
\begin{proof}
The symmetric stochastic matrix $P=D^{-1}A_{H}$ has eigenvalue one
on the constants, and $D\rho$ is the largest absolute adjacency
eigenvalue on their orthogonal complement. The zero diagonal gives
$P\ne J$, so $0<\rho\leq1$. For $\rho<1$,
\cite[Proposition~1.2]{AB} gives
$\kappa(H)\geq c_{0}\log(\frac{1}{\rho})$. Combining this with
$\kappa(H)\geq1$ proves the assertion, including $\rho=1$.
\end{proof}

\begin{lemma}\label{lem:fiber-transmission}
Suppose $H$ satisfies condition~\ref{item:fiber-polynomial-transmission}
of Definition~\ref{def:logarithmic-conditions} on $q\geq2$ equal parts.
With $\rho_{\mathrm{fib}}$ defined there, one has
\begin{align*}
 \kappa(H)\geq
 \frac{\kappa(K_{q})}{1+q\rho_{\mathrm{fib}}}
 \geq\frac{c\log q}{1+q\rho_{\mathrm{fib}}}
\end{align*}
for an absolute $c>0$.
\end{lemma}

\begin{proof}
We use the partition argument of \cite[Theorem~1.3]{AB}.
Let $a=(a_{ij})_{i<j}$ be a nonzero weighting of $K_{q}$. We first record
the normalization estimate
\begin{align}
 \sum_{i<j}|a_{ij}|\leq q\,\mathscr{I}_{K_{q}}(a).
 \label{eq:complete-hard-form}
\end{align}
Indeed, label the vertices by residues modulo $q$ and group each
edge $ij$ according to $i+j\pmod q$. Each group is a matching.
For a fixed matching assign its vertex pairs independent fair first
signs, choosing each second sign to make its edge contribution
$|a_{ij}|$. Give every unmatched vertex an independent fair sign.
The other edges have mean contribution zero. Thus the total absolute
weight of each matching is at most $\mathscr{I}_{K_{q}}(a)$, proving
\eqref{eq:complete-hard-form}.

For $u\in V_{i}$, $v\in V_{j}$ with $i<j$, lift $a$ to the weighting
$\widetilde a_{uv}=r^{-1}a_{ij}T_{ij}(u,v)$ and give all other edges
weight zero. The matrices $T_{ij}$ have all row and column sums one.
Assigning a common unit vector $x_{i}$ to every vertex of $V_{i}$ gives that
\begin{align}
 \mathscr{V}_{H}(\widetilde a)\geq \mathscr{V}_{K_{q}}(a).
 \label{eq:fiber-vector-transfer}
\end{align}
For a sign assignment with restriction $f_{i}$ to $V_{i}$, set $\displaystyle m_{i}=r^{-1}\sum_{u\in V_{i}}f_{i}(u)$ and $g_{i}=f_{i}-m_{i}\mathbf{1}$.
Then $|m_{i}|\leq1$, $g_{i}$ is orthogonal to the constants, and
$\|g_{i}\|_{2}^{2}=1-m_{i}^{2}\leq1$. Double stochasticity yields that
\begin{align*}
 \langle f_{i},T_{ij}f_{j}\rangle
 =m_{i} m_{j}+\langle g_{i},(T_{ij}-J_{ij})g_{j}\rangle .
\end{align*}
The first terms contribute at most $\mathscr{I}_{K_{q}}(a)$ because
$\sum_{i<j}a_{ij}m_{i} m_{j}$ is affine in each $m_{i}$. The remaining terms contribute at most $\displaystyle \rho_{\mathrm{fib}}\sum_{i<j}|a_{ij}|$.
Consequently
\begin{align}
 \mathscr{I}_{H}(\widetilde a)
 \leq (1+q\rho_{\mathrm{fib}})\mathscr{I}_{K_{q}}(a).
 \label{eq:fiber-sign-transfer}
\end{align}
Taking ratios in \eqref{eq:fiber-vector-transfer} and
\eqref{eq:fiber-sign-transfer} and then the supremum over $a$
gives the first inequality in Lemma~\ref{lem:fiber-transmission}.
The complete-graph lower bound of \cite{AMMN} gives the second.
\end{proof}

\begin{theorem}\label{thm:conditional-results}
If a family $\mathcal{F}$ satisfies condition~\ref{item:euclidean-core-condition}
or condition~\ref{item:transmission-condition} of
Definition~\ref{def:logarithmic-conditions}, then
\begin{align*}
 c_{1}\log\vartheta(\overline{\mathcal{G}})
 \leq\kappa(\mathcal{G})
 \leq c_{2}\log\vartheta(\overline{\mathcal{G}})
 \qquad(\mathcal{G}\in\mathcal{F}).
\end{align*}
Here $c_{1}>0$ depends only on the constants in the corresponding
condition and $c_{2}$ is absolute.
\end{theorem}
\begin{proof}
Write $t=t(\mathcal{G})$. Under condition~\ref{item:euclidean-core-condition},
Lemma~\ref{lem:euclidean-core-lower} gives $\kappa(\mathcal{G})>
(\frac{a}{L})\log t$. Under condition~\ref{item:global-polynomial-transmission}
of Definition~\ref{def:logarithmic-conditions},
Lemma~\ref{lem:global-spectral-transmission} and subgraph
monotonicity give
$\kappa(\mathcal{G})\geq c(1+\eta\log t-\log C_{0})$.
For $\eta\log t\geq 2\log C_{0}$ this yields the desired estimate,
and $\kappa(\mathcal{G})\geq1$ covers the bounded range that remains.
Under condition~\ref{item:fiber-polynomial-transmission} of
Definition~\ref{def:logarithmic-conditions},
Lemma~\ref{lem:fiber-transmission} gives
$\displaystyle \kappa(\mathcal{G})\geq\frac{c\log q}{1+C_{0}}
\geq\frac{c\eta\log t}{1+C_{0}}$. 
The upper bound is due to Alon, Makarychev, Makarychev and Naor \cite{AMMN}.
\end{proof}

\begin{remark}\label{rem:scope-and-obstruction}
For the graph $F_{m}$ of Corollary~\ref{cor:abelian-cayley-counterexample},
the full graph and its natural color partition illustrate the two
spectral conditions. Fix $a\in\mathbb{F}_{3}^{n}\setminus\{0\}$ and take
a degree-two Walsh character on the binary coordinate indexed by $a$.
For a uniformly chosen neighbor the nonzero color difference $t$ is
uniform since the number of active coordinates is $\frac{2m}{3}$ for
every $t\ne0$. The character is fixed for $\frac{m}{3}-1$ such
differences and has multiplier $\frac{1}{7}$ for the remaining
$\frac{2m}{3}$, by the weight-six
calculation in the proof of the corollary. Its eigenvalue for the
normalized adjacency matrix is therefore
\begin{align*}
 \frac{\frac{m}{3}-1+\frac{\frac{2m}{3}}{7}}{m-1}
 =\frac{3m-7}{7(m-1)}.
\end{align*}
In particular, the norm in condition~\ref{item:global-polynomial-transmission}
of Definition~\ref{def:logarithmic-conditions}
for the full graph stays bounded away from zero. For $n\geq2$, every
nonzero color difference $t$ admits some $a\ne0$ with $a\cdot t=0$.
A nonconstant character of that frozen coordinate passes unchanged
between the two color classes. Its $L^{2}$ norm is preserved, so the
norm of the corresponding channel on mean-zero functions is one.
\end{remark}

\section{Complete graphs over the real and complex fields}\label{sec:upper-estimates}
Let $\mathbb{F}$ be $\mathbb{R}$ or $\mathbb{C}$. For a nonzero self-adjoint
zero-diagonal $n\times n$ matrix $A$ over $\mathbb{F}$, set
\begin{align*}
 I(A)=\max_{|z_{i}|=1}z^{*}Az,\qquad
 V(A)=\max\{\operatorname{tr}(AG):G\succeq0,\ G_{ii}=1\}.
\end{align*}
Define $K_{\mathbb{F}}(n)=\sup_{A\ne0}\frac{V(A)}{I(A)}$. Both optima
are real. The scalar objective has zero mean and positive
variance for independent uniform signs or phases, so $I(A)>0$.
In the real case $K_{\mathbb{R}}(n)=\kappa(K_{n})$. The convention above
counts both orientations in the matrix expression.

\begin{theorem}\label{thm:graph-quantitative}
As $n\to\infty$, we have
\begin{align*}
\log n-5\log\log n-\log\log\log n-O(1)\leq K_{\mathbb{R}}(n)\leq \log n-\log\log n+O(1),
\end{align*}
 and
\begin{align*}
\frac{1}{2}\log n-2\log\log n-\frac{1}{2}\log\log\log n-O(1)\leq K_{\mathbb{C}}(n)\leq \frac{1}{2}\log n+O(1).
\end{align*}
\end{theorem}
\begin{corollary}\label{cor:complete-graph-leading-asymptotics}
One has $\displaystyle \lim_{n\rightarrow\infty}\frac{K_{\mathbb{R}}(n)}{\log n}=1$ and
$\displaystyle \lim_{n\rightarrow\infty}\frac{K_{\mathbb{C}}(n)}{\log n}=\frac{1}{2}$.
\end{corollary}
\begin{proof}Divide the two estimates in Theorem~\ref{thm:graph-quantitative}
by $\log n$. The error terms tend to zero after division.\end{proof}

\subsection{Lower bounds from spherical coverings}\label{sec:graph-quantitative}
A spanning frame gives a concrete weighting. A negative quadratic term
on the orthogonal complement of its range controls the scalar score.

\begin{lemma}\label{thm:graph-penalty}
Let $X\in\mathbb{R}^{m\times d}$ have unit rows $x_{i}^{\top}$ spanning
$\mathbb{R}^{d}$. Suppose
$\displaystyle \max_{i}|\langle x_{i},u\rangle|\geq r\|u\|_{2}$ for all $u$,
where $r>0$.
For an integer $k\geq2$ and $\beta>\frac{1}{r^{2}}$, let 
\begin{align*}
\tau=\frac{\operatorname{tr}M}{k},\qquad L=\frac{\beta}{\beta r^{2}-1}
\end{align*}
were $X^{+}=(X^{\top} X)^{-1}X^{\top},$ $P=XX^{+},$ $M=(X^{+})^{\top} X^{+}-\beta(I-P).$
Assign to $K_{mk}$ the symmetric matrix
$A=\operatorname{offdiag}(M\otimes \frac{J_{k}}{k^{2}})$, where $J_{k}$ is the all-ones matrix and $\operatorname{offdiag}$ sets the diagonal to zero. If
$d>\tau$, the vector-to-sign ratio of $A$ is at least
$\displaystyle \frac{d-\tau}{L-\tau}$.
\end{lemma}

\begin{proof}
Group the $mk$ vertices into $m$ blocks of $k$ vertices. If $y_{i}$ is
the mean of the signs in block $i$, the ordered-pair objective
is $y^{\top} My-\tau$. Using ordered pairs doubles both the vector
and scalar objectives and leaves their ratio unchanged. The diagonal
subtraction is $\tau$, since all signs have square one.

Decompose $y$ as $Xu+e$, where $u=X^{+}y$ and $e=(I-P)y$.
The covering condition and $|y_{i}|\leq1$ give
$r\|u\|_{2}\leq 1+\|e\|_{2}$. Since $P$ is the orthogonal projection
onto the range of $X$, this yields that
\begin{align*} y^{\top} My=\|u\|_{2}^{2}-\beta\|e\|_{2}^{2}
 \leq\max_{s\geq0}\left(\frac{(1+s)^{2}}{r^{2}}-\beta s^{2}\right)
 =L.
\end{align*}
For the vector strategy assign $x_{i}$ throughout block $i$. Its
ordered-pair score is $\operatorname{tr}(X^{\top} M X)-\tau=d-\tau$,
since $X^{+}X=I_{d}$ and $(I-P)X=0$. The sign maximum is positive when
$d>\tau$ since $A$ is then nonzero. Thus $L-\tau>0$ as well.
\end{proof}

If $X=U(X^{\top} X)^{\frac{1}{2}}$ is the polar decomposition, then
$U^{\top} U=I_{d}$ and $M=U(X^{\top} X)^{-1}U^{\top}-\beta(I-UU^{\top})$.
Over $\mathbb{C}$, write the rows of $X$ as $x_{i}^{*}$ and let the vector
correlation matrix be $XX^{*}$. Then the vector score before the diagonal
subtraction is $\operatorname{tr}(MXX^{*})=d$, and the same calculation
holds with adjoints in place of transposes. One takes the Hermitian quadratic form and the usual complex
correlation matrix, assigning a copy of its row vector to each vertex
in a block. The mean of unit phases lies in the unit disk, so the
bound on $y^{*}My$ is identical.

\begin{proposition}\label{thm:graph-quantitative-lower}
As $n\rightarrow\infty$, we have
\begin{align*}
K_{\mathbb{R}}(n)\geq\log{n}-5\log\log{n}-\log\log\log{n}-O(1),
\end{align*}
and
\begin{align*}
K_{\mathbb{C}}(n)\geq\frac{1}{2}\log{n}-2\log\log{n}-\frac{1}{2}\log\log\log{n}-O(1).
\end{align*}
In particular the complex lower bound has leading coefficient $\displaystyle \frac{1}{2}$. 
The matrices here use a probabilistically chosen covering
frame and the explicit coefficient formula of
Lemma~\ref{thm:graph-penalty}.
\end{proposition}

\begin{proof}
Use the matrix $M$ and its diagonal correction $\tau$ from
Lemma~\ref{thm:graph-penalty}, over either scalar field. We use the same
quadratic form with a new penalty parameter. The estimate below
requires only $\displaystyle \beta>\frac{1}{sr^{2}}$.
Suppose at least $s$ rows satisfy $|(Xu)_{i}|\geq r\|u\|_{2}$ for each
$u$. 
For $u=X^{+}y$ and $e=y-Xu$, some such row has
$\displaystyle |e_{i}|\leq\frac{\|e\|_{2}}{\sqrt{s}}$. 
Thus $\displaystyle r\|u\|_{2}\leq1+\frac{\|e\|_{2}}{\sqrt{s}}$.
Set
\begin{align*} \beta=\frac{1+\sqrt{\frac{sk}{m}}}{s r^{2}},\qquad
 H=\max_{v\geq0}\left\{\frac{(1+\frac{v}{\sqrt{s}})^{2}}{r^{2}}-\beta v^{2}\right\}
   =\frac{\beta}{\beta r^{2}-\frac{1}{s}}.
\end{align*}
This gives $y^{*}My\leq H$. We have $-\tau\leq\frac{\beta m}{k}$ since
$\operatorname{tr}M=\operatorname{tr}((X^{*}X)^{-1})-\beta(m-d)$.
The sign or phase average of the scalar objective is zero and its
upper bound is $H-\tau$, so $\tau\leq H$. 
Suppose $d>H$.
The vector objective is then positive and the scalar maximum is positive as well. 
The function $\displaystyle v\mapsto\frac{d+v}{H+v}$ decreases for $H+v>0$. 
Consequently
\begin{align*} K_{\mathbb{F}}(mk)\ \geq\
 \frac{d+\frac{\beta m}{k}}{H+\frac{\beta m}{k}}
 \ \geq\ \frac{d}{H+\frac{\beta m}{k}}
 =\frac{d r^{2}}{(1+\sqrt{\frac{m}{sk}})^{2}}.
\end{align*}
For each sufficiently large $n$ choose
\begin{align*}
 d=\left\lceil(\log{n})^{2}\right\rceil,\quad
 s=\left\lceil(\log{n})^{2}\log\log{n}\right\rceil,\quad
 m=\left\lfloor\frac{\sqrt{ns}}{\log{n}}\right\rfloor,\quad
 k=\lfloor\frac{n}{m}\rfloor,\quad
 h=(d\log{n})^{-\frac{1}{2}}.
\end{align*}
For an absolute constant $B>0$ to be chosen, define $b>0$ by
\begin{align*}
 d b^{2}=
 \begin{cases}
 \log{n}-5\log\log{n}-\log\log\log{n}-B,
 &\mathbb{F}=\mathbb{R},\\
 \frac{1}{2}\log{n}-2\log\log{n}
 -\frac{1}{2}\log\log\log{n}-B,
 &\mathbb{F}=\mathbb{C}.
 \end{cases}
\end{align*}
We seek $s$ covering rows per direction for $r=b-h$. Fix a unit direction
$v$ and let $p=\mathbb{P}\{|\langle U,v\rangle|\geq b\}$ for a
uniform unit vector $U$. Over $\mathbb{R}$ the coordinate density
$\displaystyle \frac{\Gamma(\frac{d}{2})}{\sqrt{\pi}\Gamma(\frac{d-1}{2})}(1-t^{2})^{\frac{d-3}{2}}$ has normalizing factor of
order $\sqrt{d}$. 
Integrating over $[b,b+h]$ gives, for an absolute
constant $c>0$,
\begin{align*}
 p\geq c\sqrt{d}\,h\,
       (1-(b+h)^{2})^{\frac{d-3}{2}}
   \geq c'(\log{n})^{-\frac{1}{2}}\exp(-\frac{db^{2}}{2}).
\end{align*}
Indeed $dbh=O(1)$, $\displaystyle dh^{2}=\frac{1}{\log{n}}$ and $d(b+h)^{4}=O(1)$, so expanding
$\log(1-(b+h)^{2})$ produces a bounded error in the exponent.
Over $\mathbb{C}$, the squared modulus of the first coordinate is
$\displaystyle \frac{E_{1}}{E_{1}+\cdots+E_{d}}$ for independent unit exponentials.
Conditioning on $E_{2},\ldots,E_{d}$ and using their Laplace transforms gives
$p=(1-b^{2})^{d-1}\geq c'\exp(-db^{2})$, since $db^{4}=O(1)$.
The cap estimates use absolute constants independent of $B$, since
$db^{2}\leq\log{n}$ in both cases. As
$\displaystyle m\sim \sqrt{n\log\log{n}}$, substitution gives
$\displaystyle mp\geq c''e^{\frac{B}{2}}(\log{n})^{2}\log\log{n}$ over $\mathbb{R}$ and
$\displaystyle mp\geq c''e^{B}(\log{n})^{2}\log\log{n}$ over $\mathbb{C}$.

Take a Euclidean $h$-net $\mathcal{N}$ of the unit sphere of size at most
$\displaystyle (1+\frac{2}{h})^{2d}$, by the disjoint-ball volume estimate in real
dimension at most $2d$. 
Since
$\log|\mathcal{N}|=O((\log{n})^{2}\log\log{n})$,
choose $B$ large enough that $mp\geq8(s+\log|\mathcal{N}|)$.
For independent rows the number of hits at each fixed net point has
binomial distribution with mean $mp$. By the multiplicative Chernoff bound the probability of fewer than $s$ hits is at most
$\displaystyle \exp(-\frac{mp}{8})$.
A union bound gives failure probability less than one.
Hence there is a frame with at least $s$ hits for every net point at
threshold $b$. 
All those hits persist for any unit vector within distance $h$ at threshold $r=b-h$. 
The rows span, since $r>0$. 
Here
$dr^{2}=db^{2}-O(1)$, $\displaystyle \sqrt{\frac{m}{sk}}=O(\frac{1}{\log{n}})$ and
$H=O(\log{n})<d$.
The finite estimate therefore gives $K_{\mathbb{F}}(mk)\geq db^{2}-O(1)$.
Zero edge weights on the remaining vertices give the same bound on $K_{\mathbb{F}}(n)$.
\end{proof}

\subsection{Dual reduction and random equipartitions}

In the full-matrix convention, a real edge weight $w_{ij}$ corresponds to the entries $\displaystyle A_{ij}=A_{ji}=\frac{w_{ij}}{2}$. 
This convention preserves both the scalar and vector objectives. 
For $\mathbb{F}=\mathbb{R}$ or
$\mathbb{C}$, write $\mathbb{T}_{\mathbb{F}}=\{a\in\mathbb{F}:|a|=1\}$ and use $^{*}$ for the adjoint over either field.

\begin{lemma}\label{lem:complete-graph-dual-reduction}
For $n\geq2$ and either field, we have
\begin{align*}
 \frac{1}{K_{\mathbb{F}}(n)}
 =\inf_{\substack{B,G\succeq0,\ \operatorname{tr} B=1\\
                    G_{ii}=1,\ BG=0}}
 \left(1-\min_{z\in\mathbb{T}_{\mathbb{F}}^{n}}z^{*}Bz\right).
\end{align*}
Both matrices in the infimum are self-adjoint over $\mathbb{F}$.
\end{lemma}
\begin{proof}
For a nonzero self-adjoint zero-diagonal matrix $A$, let $I(A)$
and $V(A)$ denote its scalar and vector maxima. For independent
uniform $z_{i}\in\mathbb{T}_{\mathbb{F}}$, $z^{*}Az$ is real and has
mean zero. 
Its second moment is $\displaystyle 4\sum_{i<j}A_{ij}^{2}$ over
$\mathbb{R}$ and $\displaystyle \sum_{i\neq j}|A_{ij}|^{2}$ over $\mathbb{C}$.
Hence $0<I(A)\leq V(A)$, and rescaling allows us to take $V(A)=1$.

The feasible correlation matrices are compact since their entries have modulus at most one. 
The semidefinite dual of $V(A)$ is
\begin{align*}
 \min\{\operatorname{tr}D:D\text{ real diagonal},\ D-A\succeq0\}.
\end{align*}
The primal point $I_{n}$ and the dual point $cI_{n}$ with
$c>\|A\|_{\mathrm{op}}$ are strictly feasible. 
Strong duality therefore gives optimizers $G,D$ with
$\operatorname{tr}(AG)=\operatorname{tr} D=1$. 
Set $B=D-A$.
Then $B\succeq0$, $\operatorname{tr}B=1$ and
$\operatorname{tr}(BG)=0$. 
In particular
$\displaystyle \|B^{\frac{1}{2}}G^{\frac{1}{2}}\|_{\mathrm{HS}}^{2}=0$, so $BG=0$.
Every $z\in\mathbb{T}_{\mathbb{F}}^{n}$ satisfies
$z^{*}Az=1-z^{*}Bz$.

Conversely, from any admissible $B,G$ take $D=\operatorname{diag}
(B_{11},\ldots,B_{nn})$ and $A=D-B$. This $A$ has zero diagonal.
The dual certificate $D$ gives $V(A)\leq1$, and $G$ attains
$\operatorname{tr}(AG)=1$. Thus $A\ne0$ and $I(A)=1-\min_{z} z^{*}Bz$.
Taking the infimum of $\displaystyle \frac{I(A)}{V(A)}$ proves the formula.
\end{proof}

\begin{lemma}\label{lem:random-equipartition-identity}
Let $n=km$ with $k\geq1$, $m\geq2$, and choose a uniformly random
labelled partition $\pi=(I_{1},\ldots,I_{k})$ of $[n]=\{1,\ldots,n\}$
into blocks of size $m$. Suppose $v_{1},\ldots,v_{n}$ are vectors in a
real or complex Hilbert space and $\sum_{i} v_{i}=0$. For $T\subseteq[n]$,
define
\begin{align*}
 r=|T|,\qquad V_{T}=\sum_{i\in T}v_{i},\qquad
 Z_{T}=\sum_{a:\,I_{a}\cap T\ne\varnothing}\sum_{i\in I_{a}}v_{i}.
\end{align*}
If $|T^{c}|\geq m$, let $\alpha_{r}$ be the probability that the block
of one fixed index in $T^{c}$ avoids $T$, and $\beta_{r}$ the probability
that the blocks of two fixed distinct indices in $T^{c}$ both avoid $T$.
Then
\begin{align*}
 \mathbb{E}_{\pi}\|Z_{T}\|^{2}
   =\beta_{r}\|V_{T}\|^{2}+
     (\alpha_{r}-\beta_{r})\sum_{i\in T^{c}}\|v_{i}\|^{2}.
\end{align*}
Moreover,
\begin{align*}
 0\leq\beta_{r}\leq\alpha_{r}\leq e^{-\frac{r(m-1)}{n-1}},\qquad
 0\leq\alpha_{r}-\beta_{r}\leq\frac{r(m-1)}{n-1}.
\end{align*}
If $|T^{c}|<m$, then $Z_{T}=0$.
\end{lemma}
\begin{proof}
For $i\in T^{c}$ let $a_{i}$ be the indicator that its block avoids
$T$. 
The zero sum implies $\displaystyle Z_{T}=-\sum_{i\in T^{c}}a_{i} v_{i}$.
By exchangeability the diagonal coefficients in the expected squared norm are $\alpha_{r}$ and the off-diagonal coefficients are $\beta_{r}$. 
Since $\displaystyle \sum_{i\in T^{c}}v_{i}=-V_{T}$, this proves the identity.
The other $m-1$ indices in the block of $i$ form a uniform subset of $[n]\setminus\{i\}$. 
Hence
\begin{align*}
 \alpha_{r}=\frac{\binom{n-r-1}{m-1}}{\binom{n-1}{m-1}}
 =\prod_{j=0}^{m-2}\left(1-\frac{r}{n-1-j}\right)
 \leq e^{-\frac{r(m-1)}{n-1}}.
\end{align*}
For distinct $i,j\in T^{c}$, the difference $\alpha_{r}-\beta_{r}$ is the
probability that $a_{i}=1$ and $a_{j}=0$. 
A union bound over $u\in T$ gives $\displaystyle \mathbb{P}(a_{j}=0)\leq \frac{r(m-1)}{n-1}$. 
Finally, if $|T^{c}|<m$,
every block meets $T$ and $\displaystyle Z_{T}=\sum_{i} v_{i}=0$.
\end{proof}

\subsection{The real upper estimate}

\begin{lemma}\label{lem:real-gaussian-tail-moments}
If $X,Y$ are jointly standard real Gaussian variables, then,
uniformly in their correlation, for $u\geq2$,
\begin{align*}
 \mathbb{P}(Y^{2}>u)\leq C u^{-\frac{1}{2}}e^{-\frac{u}{2}},
 \qquad
 \mathbb{E}\!\left[X^{2}\mathbf{1}_{\{Y^{2}>u\}}\right]
          \leq C\sqrt{u}\,e^{-\frac{u}{2}}.
\end{align*}
\end{lemma}
\begin{proof}
Write $a=\sqrt u$, let $\phi$ be the standard Gaussian density and
define $\overline\Phi(a)=\int_{a}^{\infty}\phi(s)\,ds$. Gaussian regression
gives $\mathbb{E}(X^{2}\mid Y)=1-\rho^{2}+\rho^{2}Y^{2}$ for
$\rho=\mathbb{E}(XY)$, including $|\rho|=1$.
The estimates follow from $\displaystyle \overline\Phi(a)\leq\frac{\phi(a)}{a}$ and
$\mathbb{E}[Y^{2}\mathbf{1}_{\{|Y|>a\}}]=2a\phi(a)+2\overline\Phi(a)$.
\end{proof}

\begin{lemma}\label{lem:real-random-block-estimates}
Let $n=m^{2}$, $m\geq2$, and take an admissible real pair $B,G$ in
Lemma~\ref{lem:complete-graph-dual-reduction}. Write $B=H^{\mathsf{T}}H$,
$b_{i}=He_{i}$ and let $W$ be a centered real Gaussian vector with covariance
$G$. Independently choose a uniform equipartition of $[n]$ into
$m$ blocks of size $m$. For $t\geq2$, define
\begin{align*}
 M_{a}=\max_{i\in I_{a}} W_{i}^{2},\qquad s_{a}=\max\{t,M_{a}\},\qquad
 Y_{a}=\sum_{i\in I_{a}}b_{i}W_{i}.
\end{align*}
There is an absolute constant $C$ such that
\begin{align*}
\mathbb{E}\left\|\sum_{a}(s_{a}^{-\frac{1}{2}}-t^{-\frac{1}{2}})Y_{a}\right\|^{2}\leq C m t^{-\frac{5}{2}}e^{-\frac{t}{2}},
\end{align*}
and
\begin{align*}
\mathbb{E}\sum_{a}\frac{1}{s_{a}}\sum_{i\in I_{a}} B_{ii}W_{i}^{2}\geq\frac{1}{t}-C\sqrt m\, t^{-\frac{9}{4}}e^{-\frac{t}{4}}.
\end{align*}
\end{lemma}
\begin{proof}
Since $\mathbb{E}\|HW\|^{2}=\operatorname{tr}(BG)=0$, almost surely
$\sum_{i} b_{i}W_{i}=0$. Conditional on such a $W$, for $u\geq t$ let
\begin{align*}
 T_{u}=\{i:W_{i}^{2}>u\},\quad r=|T_{u}|,\quad
 Z_{u}=\sum_{a:I_{a}\cap T_{u}\ne\varnothing}Y_{a} .
\end{align*}
When $|T_{u}^{c}|\geq m$, the equipartition identity gives that
\begin{align*}
 \mathbb{E}_{\pi}\|Z_{u}\|^{2}
 =\beta_{r}\left\|\sum_{i\in T_{u}}b_{i}W_{i}\right\|^{2}+
   (\alpha_{r}-\beta_{r})\sum_{i\notin T_{u}}B_{ii}W_{i}^{2} .
\end{align*}
The squared norm in the first term is bounded by
$r\sum_{i\in T_{u}}B_{ii}W_{i}^{2}$. Since
$\frac{m-1}{n-1}=\frac{1}{m+1}$, Lemma~\ref{lem:random-equipartition-identity}
gives $r\beta_{r}\leq r e^{-\frac{r}{m+1}}\leq C m$
and $\alpha_{r}-\beta_{r}\leq \frac{r}{m+1}$. The resulting upper bound
also holds when $|T_{u}^{c}|<m$, because then $Z_{u}=0$.
Take the Gaussian expectation of its first term and use
Lemma~\ref{lem:real-gaussian-tail-moments} and $\sum_{i}B_{ii}=1$ to
bound it by $C m\sqrt u\,e^{-\frac{u}{2}}$. For the second term,
\begin{align*}
 \mathbb{E}\left[r\sum_{i} B_{ii}W_{i}^{2}\right]
  =\sum_{i,j} B_{ii}\mathbb{E}\!\left[W_{i}^{2}\mathbf{1}_{\{W_{j}^{2}>u\}}\right]
  \leq C n\sqrt u\,e^{-\frac{u}{2}}.
\end{align*}
Dividing by $m+1$ yields the same bound. Thus
$\mathbb{E}_{\pi,W}\|Z_{u}\|^{2}\leq C m\sqrt u\,e^{-\frac{u}{2}}$. Now
\begin{align*}
 t^{-\frac{1}{2}}-s_{a}^{-\frac{1}{2}}
 =\int_{t}^{\infty} \frac{\mathbf{1}_{\{M_{a}>u\}}}{2u^{\frac{3}{2}}}\,du .
\end{align*}
Minkowski's integral inequality gives that
\begin{align*}
 \left\|\sum_{a}(s_{a}^{-\frac{1}{2}}-t^{-\frac{1}{2}})Y_{a}\right\|_{L^{2}}
 \leq C\sqrt m\int_{t}^{\infty} u^{-\frac{5}{4}}e^{-\frac{u}{4}}\,du
 \leq C'\sqrt m\,t^{-\frac{5}{4}}e^{-\frac{t}{4}}.
\end{align*}
Squaring proves the first assertion.

For the second assertion fix the partition. For $v\geq0$ the union
bound and the one-variable Gaussian tail give that
\begin{align*}
 \mathbb{P}_{W}(M_{a}>t+v)
 \leq C m t^{-\frac{1}{2}}e^{-\frac{t}{2}}e^{-\frac{v}{2}}.
\end{align*}
Integrating against $2v\,dv$ gives
$\mathbb{E}_{W}(M_{a}-t)_{+}^{2}\leq C m t^{-\frac{1}{2}}e^{-\frac{t}{2}}$. Thus for every
$i\in I_{a}$, the Cauchy--Schwarz inequality and $\mathbb{E}W_{i}^{4}=3$ yield that
\begin{align*}
 \mathbb{E}_{W}[W_{i}^{2}(M_{a}-t)_{+}]\leq C\sqrt m\,t^{-\frac{1}{4}}e^{-\frac{t}{4}}.
\end{align*}
Since $\displaystyle 0\leq \frac{1}{t}-\frac{1}{s_{a}}\leq \frac{(M_{a}-t)_{+}}{t^{2}}$, summing with weights $B_{ii}$ of total mass one proves the asserted lower bound, uniformly over the partition.
\end{proof}

\begin{proposition}\label{thm:complete-graph-real-upper}
As $n\to\infty$, we have
\begin{align*}
 K_{\mathbb{R}}(n)\leq\log n-\log\log n+O(1).
\end{align*}
\end{proposition}
\begin{proof}
First take $n=m^{2}$ and fix an admissible pair $B,G$. In the notation of
Lemma~\ref{lem:real-random-block-estimates}, set $\displaystyle w_{i}=\frac{W_{i}}{\sqrt{s_{a}}}$ for $i\in I_{a}$. 
Conditional on $w$, choose independent signs with
$\displaystyle \mathbb{P}(\varepsilon_{i}=1\mid w)=\frac{1+w_{i}}{2}$. Then
\begin{align*}
 \mathbb{E}(\varepsilon^{\mathsf{T}}B\varepsilon\mid w)
  =w^{\mathsf{T}}Bw+\sum_{i} B_{ii}(1-w_{i}^{2}).
\end{align*}
Here $\displaystyle w^{\mathsf{T}}Bw=\|\sum_{a}(s_{a}^{-\frac{1}{2}}-t^{-\frac{1}{2}})Y_{a}\|^{2}$
since $\displaystyle \sum_{a} Y_{a}=0$ almost surely. 
The lemma shows that
\begin{align*}
 1-\min_{\varepsilon}\varepsilon^{\mathsf{T}}B\varepsilon
 \geq \frac{1}{t}-C\sqrt m\, t^{-\frac{9}{4}}e^{-\frac{t}{4}}-C m t^{-\frac{5}{2}}e^{-\frac{t}{2}}.
\end{align*}
Take $t=2\log m-\log\log m$ for $m$ sufficiently large. Then
$m e^{-\frac{t}{2}}=\sqrt{\log m}=O(\sqrt t)$, so the right-hand side is
at least $t^{-1}-C't^{-2}$. Taking the infimum and inverting gives
$K_{\mathbb{R}}(m^{2})\leq \frac{t}{1-\frac{C'}{t}}=t+O(1)$.
Finally take $m=\lceil\sqrt n\rceil$. Zero extension gives
$K_{\mathbb{R}}(n)\leq K_{\mathbb{R}}(m^{2})$, and
$2\log m-\log\log m=\log n-\log\log n+O(1)$.
\end{proof}

\subsection{The complex upper estimate}

For zero-diagonal Hermitian objectives, So, Zhang and Ye proved a
logarithmic upper bound for the ratio between the semidefinite optimum
and the optimum over unit phases \cite[Corollary~3]{SZY}. We now estimate
the leading coefficient using the exponential tail of a squared complex
Gaussian and the equipartition identity.

\begin{lemma}\label{lem:complex-gaussian-tail-moments}
Let $X,Y$ be centered jointly proper complex Gaussian random variables
with $\mathbb{E}|X|^{2}=\mathbb{E}|Y|^{2}=1$. If
$\rho=\mathbb{E}(X\overline Y)$, then for $u\geq0$,
\begin{align*}
 \mathbb{E}\bigl[|X|^{2}\mathbf{1}_{\{|Y|^{2}>u\}}\bigr]
   =(1+|\rho|^{2} u)e^{-u}.
\end{align*}
\end{lemma}

\begin{proof}
A standard complex Gaussian is $\frac{U+iV}{\sqrt{2}}$ for independent
standard real Gaussians $U,V$. Thus $|Y|^{2}$ has exponential density
$e^{-v}$ on $v>0$. Joint properness gives the regression
$X=\rho Y+\sqrt{1-|\rho|^{2}}\,Z$ in distribution with $Z$ an
independent standard complex Gaussian. Consequently the conditional
second moment is $1-|\rho|^{2}+|\rho|^{2}|Y|^{2}$. Integrating it over
$|Y|^{2}>u$ gives the formula, including when $|\rho|=1$.
\end{proof}

\begin{lemma}\label{lem:complex-random-block-estimates}
Let $n=m^{2}$ with $m\geq2$ and let $B,G$ be Hermitian positive semidefinite
$n\times n$ matrices with $\operatorname{tr}B=1$, $G_{ii}=1$ and
$BG=0$. Write $B=H^{*}H$ and $b_{i}=He_{i}$. Independently sample a centered
proper complex Gaussian vector $W$ of covariance $G$ and a uniform
equipartition $I_{1},\ldots,I_{m}$ of $\{1,\ldots,n\}$ into sets of size $m$.
For $t\geq2$, define
\begin{align*}
 M_{a}=\max_{i\in I_{a}}|W_{i}|^{2},\qquad s_{a}=\max\{t,M_{a}\},
 \qquad Y_{a}=\sum_{i\in I_{a}} b_{i} W_{i} .
\end{align*}
Then for an absolute constant $C$,
\begin{align*}
 \mathbb{E}\left\|\sum_{a} (s_{a}^{-\frac{1}{2}}-t^{-\frac{1}{2}})Y_{a}\right\|^{2}\leq C\frac{m e^{-t}}{t^{2}},
\end{align*}
and
\begin{align*}
 \mathbb{E}\sum_{a}\frac{1}{s_{a}}\sum_{i\in I_{a}} B_{ii}|W_{i}|^{2}\geq \frac{1}{t}-\frac{2\sqrt{m e^{-t}}}{t^{2}}.
\end{align*}
\end{lemma}

\begin{proof}
Writing $W=G^{\frac{1}{2}}\xi$ for a vector $\xi$ of independent standard
complex Gaussians gives
$\mathbb{E}\|HW\|^{2}=\operatorname{tr}(BG)=0$.
Hence $\displaystyle \sum_{i} b_{i}W_{i}=0$ almost surely. 
For $u\geq t$, let
$T=\{i: |W_{i}|^{2}>u\}$, $r=|T|$, and
$Z_{u}=\sum_{a:I_{a}\cap T\ne\varnothing}Y_{a}$. Conditionally on $W$,
Lemma~\ref{lem:random-equipartition-identity} gives that
\begin{align*}
 \mathbb{E}_{\pi}\|Z_{u}\|^{2}
 =\beta_{r}\Big\|\sum_{i\in T} b_{i}W_{i}\Big\|^{2}
   +(\alpha_{r}-\beta_{r})\sum_{i\notin T} B_{ii}|W_{i}|^{2}
\end{align*}
when $|T^{\mathrm{c}}|\geq m$. Otherwise $Z_{u}=0$.
Since $\displaystyle \frac{m-1}{n-1}=\frac{1}{m+1}$, the bounds in that lemma imply that
$r\beta_{r}\leq r e^{-\frac{r}{m+1}}\leq C m$ and
$\displaystyle \alpha_{r}-\beta_{r}\leq \frac{r}{m+1}$. 
The Cauchy--Schwarz inequality bounds the squared
norm above by $\displaystyle r\sum_{i\in T} B_{ii}|W_{i}|^{2}$. 
Using $\displaystyle \sum_{i}B_{ii}=1$ and the preceding Gaussian lemma for every pair $(W_{i},W_{j})$, we obtain
\begin{align*}
 \mathbb{E}\|Z_{u}\|^{2}
 &\leq Cm\sum_{i} B_{ii}\mathbb{E}\bigl[|W_{i}|^{2}\mathbf{1}_{\{i\in T\}}\bigr]
 +\frac{1}{m+1}\sum_{i,j} B_{ii}
    \mathbb{E}\bigl[|W_{i}|^{2}\mathbf{1}_{\{j\in T\}}\bigr]\\
 &\leq C m(u+1)e^{-u}.
\end{align*}
Integrating $\frac{\mathbf{1}_{\{M_{a}>u\}}}{2u^{\frac{3}{2}}}$ over $u\geq t$
gives $t^{-\frac{1}{2}}-s_{a}^{-\frac{1}{2}}$. Minkowski's integral inequality yields that
\begin{align*}
 \left\|\sum_{a}(s_{a}^{-\frac{1}{2}}-t^{-\frac{1}{2}})Y_{a}\right\|_{L^{2}}
 \leq C\sqrt m\int_{t}^{\infty}
       \frac{\sqrt{u+1}}{u^{\frac{3}{2}}}e^{-\frac{u}{2}}\,du
 \leq C\sqrt m\,t^{-1}e^{-\frac{t}{2}}.
\end{align*}
Squaring gives the first estimate.

For the second estimate fix any partition. For $v\geq0$ the union
bound gives $\mathbb{P}_{W}(M_{a}>t+v)\leq m e^{-t-v}$. Integration
shows that $\mathbb{E}_{W}[(M_{a}-t)_{+}^{2}]\leq 2m e^{-t}$. Since
$\mathbb{E}|W_{i}|^{4}=2$, the Cauchy--Schwarz inequality gives that
\begin{align*}
 \mathbb{E}_{W}\bigl[|W_{i}|^{2}(M_{a}-t)_{+}\bigr]\leq 2\sqrt{m e^{-t}}
 \qquad(i\in I_{a}).
\end{align*}
Now use $\displaystyle s_{a}^{-1}\geq t^{-1}-\frac{(M_{a}-t)_{+}}{t^{2}}$, multiply by $B_{ii}|W_{i}|^{2}$, and sum. 
The unit coordinate variances and $\displaystyle \sum_{i} B_{ii}=1$ give the claimed retained mass.
\end{proof}

\begin{proposition}\label{thm:complete-graph-complex-upper}
As $n\to\infty$, we have
\begin{align*}
 K_{\mathbb{C}}(n)\leq \frac{1}{2}\log n+O(1).
\end{align*}
\end{proposition}

\begin{proof}
Take $n=m^{2}$ first, and fix any pair $B,G$ from
Lemma~\ref{lem:complete-graph-dual-reduction} over $\mathbb{C}$.
With the preceding notation set $\displaystyle w_{i}=\frac{W_{i}}{\sqrt{s_{a}}}$ for $i\in I_{a}$.
Conditionally on $w$, draw independent unit phases $z_{i}$ of mean $w_{i}$.
For $w_{i}\ne0$ one may take $\displaystyle z_{i}=\pm\frac{w_{i}}{|w_{i}|}$ with probabilities
$\displaystyle \frac{1\pm |w_{i}|}{2}$. 
At $w_{i}=0$ take a fair sign. 
Independence gives that
\begin{align*}
 \mathbb{E}(z^{*}Bz\mid w)=w^{*}Bw+\sum_{i} B_{ii}(1-|w_{i}|^{2}).
\end{align*}
As $\sum_{a}Y_{a}=0$, the quadratic term satisfies
$w^{*}Bw=\|\sum_{a}(s_{a}^{-\frac{1}{2}}-t^{-\frac{1}{2}})Y_{a}\|^{2}$.
Lemma~\ref{lem:complex-random-block-estimates} now gives that
\begin{align*}
 1-\min_{|z_{i}|=1} z^{*}Bz
 \geq \frac{1}{t}-\frac{2\sqrt{me^{-t}}+Cme^{-t}}{t^{2}}.
\end{align*}
For large $m$ take $t=\log m$. The right side is
$t^{-1}-O(t^{-2})$ uniformly in $B,G$. Taking the infimum over such
pairs and then the reciprocal gives $K_{\mathbb{C}}(m^{2})\leq\log m+O(1)$.
For arbitrary $n$ take $m=\lceil\sqrt n\rceil$. Extending any matrix
by zero rows and columns preserves both optima, so
$K_{\mathbb{C}}(n)\leq K_{\mathbb{C}}(m^{2})$. Since
$\log m=\frac{1}{2}\log n+O(n^{-\frac{1}{2}})$, the result follows.
\end{proof}

\begin{proof}[Proof of Theorem~\ref{thm:graph-quantitative}]
The lower estimates follow from Proposition~\ref{thm:graph-quantitative-lower}.
The matching leading upper estimates follow from
Propositions~\ref{thm:complete-graph-real-upper}
and~\ref{thm:complete-graph-complex-upper}.
\end{proof}

\section{Graph Grothendieck inequalities}
\label{sec:graphwide}

Write $\theta=\vartheta(\overline{\mathcal{G}})$. Let $\phi$ and $\Phi$
denote the density and distribution function of a standard real Gaussian.
For $\theta\geq2$, define
\begin{align*}
 T_{\theta}=\Phi^{-1}\!\left(1-\frac{1}{2\theta}\right),\qquad
 B_{\mathrm{clip}}(\theta)=
 \frac{1}{(\theta-1)
 \left(\frac{2\phi(T_{\theta})}{T_{\theta}}-\frac{1}{\theta}\right)}.
\end{align*}
Let $c_{\theta}$ be the positive solution of
$\theta\sinh c-(\theta-2)\sin c=2$.
Proposition~\ref{thm:graph-sine} proves its existence and uniqueness.

For the complex estimates, define
\begin{align*}
 h(r)
 =r\int_{0}^{\frac{\pi}{2}}
 \frac{\cos^{2}t}{\sqrt{1-r^{2}\sin^{2}t}}\,dt,
 \qquad 0\leq r\leq1.
\end{align*}
The integral formula shows that $h$ is a strictly increasing
homeomorphism of $[0,1]$ onto itself. Let
$\beta_{\theta}\in(0,1)$ be the unique solution of $\frac{4\theta}{\pi}\beta_{\theta}-(\theta-1)h^{-1}(\beta_{\theta})=1.$
The existence and uniqueness of $\beta_{\theta}$ are proved in
Proposition~\ref{thm:complex-graph-phase}. Let $J(T)=\int_{T}^{\infty}e^{-s^{2}}\,ds$ and
let $T_{\theta}^{\mathbb{C}}>0$ be the unique solution of
\begin{align}
 e^{-(T_{\theta}^{\mathbb{C}})^{2}}
 -T_{\theta}^{\mathbb{C}}J(T_{\theta}^{\mathbb{C}})
 =\frac{1}{\theta},
 \label{eq:complex-clipping-threshold}
\end{align}
and define
\begin{align*}
 B_{\mathrm{clip},\mathbb{C}}(\theta)
 =\frac{T_{\theta}^{\mathbb{C}}}
 {(\theta-1)J(T_{\theta}^{\mathbb{C}})}.
\end{align*}

\begin{theorem}\label{thm:graph-clipping-all}
Every finite simple graph $\mathcal{G}=(V,E)$ with an edge satisfies that
\begin{align*}
 K_{\mathbb{R}}(\omega(\mathcal{G}))\leq\kappa(\mathcal{G})
 \leq\min\!\left\{K_{\mathbb{R}}(|V|),\,
                \frac{\pi}{2c_{\theta}},\,B_{\mathrm{clip}}(\theta)\right\}.
\end{align*}
For Hermitian complex edge weights, we have
\begin{align*}
 K_{\mathbb{C}}(\omega(\mathcal{G}))
 \leq\kappa_{\mathbb{C}}(\mathcal{G})
 \leq\min\!\left\{K_{\mathbb{C}}(|V|),\,
                 \frac{1}{\beta_{\theta}},\,
                 B_{\mathrm{clip},\mathbb{C}}(\theta)\right\}.
\end{align*}
As $\theta\to\infty$, it follows that
\begin{align*}
B_{\mathrm{clip}}(\theta)=2\log\theta-\log\log\theta+2-\log\pi+o(1),
\end{align*}
and
\begin{align*}
B_{\mathrm{clip},\mathbb{C}}(\theta)=\log\theta+1-\log2+o(1).
\end{align*}
\end{theorem}

The real and complex lower estimates have the same subgraph origin.
Indeed, a maximum clique $K_{\omega(\mathcal{G})}$ is a subgraph of
$\mathcal{G}$, and extending a complete-graph edge weighting by zero
preserves both the scalar and vector optima. As $\omega(\mathcal{G})\to\infty$,
substituting $n=\omega(\mathcal{G})$ in
Theorem~\ref{thm:graph-quantitative} gives that
\begin{align*}
\kappa(\mathcal{G})\geq\log\omega(\mathcal{G})-5\log\log\omega(\mathcal{G})-\log\log\log\omega(\mathcal{G})-O(1),
\end{align*}
and
\begin{align*}
\kappa_{\mathbb{C}}(\mathcal{G})
 \geq\frac{1}{2}\log\omega(\mathcal{G})-2\log\log\omega(\mathcal{G})-\frac{1}{2}\log\log\log\omega(\mathcal{G})-O(1).
\end{align*}

\subsection{Real upper bounds from strict vector coloring}

Let $\theta=\vartheta(\overline{\mathcal{G}})$. 
Take a strict vector coloring
$(z_{u})$ with edge inner product $\displaystyle -\frac{1}{\theta-1}$, as in the preliminaries.
Tensoring with $z_{u}$ gives a way to reverse a vector objective on the edges.
Indeed, every unit vector assignment $x_{u}$ gives the unit assignment
$z_{u}\otimes x_{u}$, with inner product
$\displaystyle -\frac{\langle x_{u},x_{v}\rangle}{\theta-1}$ on an edge. 
Applying this to a maximizer for $-w$ shows that
\begin{align}
\label{eq:graph-asymmetry}
 \mathscr{V}_{\mathcal{G}}(-w)\leq(\theta-1)\mathscr{V}_{\mathcal{G}}(w).
\end{align}
The factor $\theta-1$ is sharp uniformly in $w$ by
\cite[Section~3]{AMMN}.

\begin{proposition}\label{thm:graph-sine}
Let $c_{\theta}$ be the unique positive solution of $\theta\sinh c_{\theta}-(\theta-2)\sin c_{\theta}=2.$
Then $\displaystyle \kappa(\mathcal{G})\leq\frac{\pi}{2c_{\theta}}$. 
In particular, for every tripartite graph with an edge, $\kappa(\mathcal{G})<1.925309$.
\end{proposition}

\begin{proof}
Because the graph has an edge, $\theta\geq2$. Let $(z_{u})$ be a strict
vector coloring with
\begin{align*}
\|z_{u}\|=1,\qquad
\langle z_{u},z_{v}\rangle=-\frac{1}{\theta-1}\quad(uv\in E).
\end{align*}
Fix any unit-vector assignment $(x_{u})$. For $c>0$, define vectors in
an orthogonal direct sum of real tensor spaces by
\begin{align*}
y_{u}=
\bigoplus_{j\geq0}\sqrt{\frac{c^{4j+1}}{(4j+1)!}}\,x_{u}^{\otimes(4j+1)}\oplus
\bigoplus_{j\geq0}\sqrt{\frac{(\theta-1)c^{4j+3}}{(4j+3)!}}\,z_{u}\otimes x_{u}^{\otimes(4j+3)}.
\end{align*}
The series of squared norms converges. For every edge $uv$, the tensor-product inner-product identity gives that
\begin{align*}
\langle y_{u},y_{v}\rangle
=\sum_{j\geq0}\frac{c^{4j+1}}{(4j+1)!}\langle x_{u},x_{v}\rangle^{4j+1}-\sum_{j\geq0}\frac{c^{4j+3}}{(4j+3)!}\langle x_{u},x_{v}\rangle^{4j+3}
=\sin(c\langle x_{u},x_{v}\rangle),
\end{align*}
and
\begin{align*}
\|y_{u}\|^{2}
=\frac{\sinh c+\sin c}{2}+(\theta-1)\frac{\sinh c-\sin c}{2}
=\frac{\theta\sinh c-(\theta-2)\sin c}{2}.
\end{align*}
The last expression is a power series with strictly positive linear
coefficient, nonnegative remaining coefficients, value zero at zero,
and limit infinity as $c\to\infty$. It is therefore strictly increasing
on $(0,\infty)$ and takes the value one at exactly one point $c_{\theta}$.
Moreover, since $\theta\geq2$ and $\sinh c\geq\sin c$,
\begin{align*}
1=\|y_{u}\|^{2}\geq\sinh c_{\theta},\qquad
0<c_{\theta}\leq\operatorname{arsinh}(1)<\frac{\pi}{2}.
\end{align*}
Hence the vectors $y_{u}$ obtained with $c=c_{\theta}$ are unit vectors.

Although the direct sum is infinite, the span of the finitely many
$y_{u}$ is finite dimensional. Let $g$ be a standard Gaussian vector
in this span and let $\varepsilon_{u}=\operatorname{sgn}\langle g,y_{u}\rangle$.
Rotational invariance in the plane generated by $y_{u},y_{v}$ gives that
\begin{align*}
\mathbb{P}(\varepsilon_{u}\neq\varepsilon_{v})=\frac{\arccos\langle y_{u},y_{v}\rangle}{\pi},
\end{align*}
and
\begin{align*}
\mathbb{E}(\varepsilon_{u}\varepsilon_{v})
=\frac{2}{\pi}\arcsin\langle y_{u},y_{v}\rangle
=\frac{2c_{\theta}}{\pi}\langle x_{u},x_{v}\rangle
\quad(uv\in E).
\end{align*}
The final equality uses $|c_{\theta}\langle x_{u},x_{v}\rangle|<\frac{\pi}{2}$.
Thus, for arbitrary real edge weights,
\begin{align*}
\mathscr{I}_{\mathcal{G}}(w)
&\geq\mathbb{E}\sum_{uv\in E}w_{uv}\varepsilon_{u}\varepsilon_{v}
=\frac{2c_{\theta}}{\pi}
\sum_{uv\in E}w_{uv}\langle x_{u},x_{v}\rangle.
\end{align*}
Choose a maximizing vector assignment and divide by the positive scalar
maximum to obtain $\displaystyle \kappa(\mathcal{G})\leq\frac{\pi}{2c_{\theta}}$.

For a tripartite graph, $\theta\leq3$. At fixed $c>0$ the squared norm
increases with $\theta$, so $c_{\theta}\geq c_{3}$. To certify the decimal bound,
set $\displaystyle c_{0}=\frac{8158672}{10^{7}}$ and let
\begin{align*}
 P(c)=c+\frac{2c^{3}}{3!}+\frac{c^{5}}{5!}+\frac{2c^{7}}{7!}
          +\frac{c^{9}}{9!}+\frac{2c^{11}}{11!}.
\end{align*}
The omitted absolute coefficients are at most $\frac{2}{j!}$ in degree $j$.
Because $c_{0}<1$, summing a geometric majorant and using rational arithmetic
gives that
\begin{align*}
 \frac{3\sinh c_{0}-\sin c_{0}}{2}
 \leq P(c_{0})+\frac{2}{13!(1-\frac{1}{14})}
 <1-2\cdot10^{-8}.
\end{align*}
Thus $c_{3}>c_{0}$, and $\pi<3.1415927$ gives
$\frac{\pi}{2c_{3}}<1.925309$.
\end{proof}

The scalar real bound of Bri\"et, de Oliveira Filho and Vallentin
\cite[Theorem~1.2]{BOV} is
\begin{align*} B_{\mathrm{BOV}}(\theta)=\frac{\pi}{2\operatorname{arsinh}(\frac{1}{\theta-1})}.
\end{align*}
Their formula
normalizes $\sinh c$ with the factor $\theta-1$. Applying the factor
only to the negative coefficients saves
$\displaystyle \frac{(\theta-2)(\sinh c+\sin c)}{2}$ in squared norm. Thus the sine
bound is strictly smaller than $B_{\mathrm{BOV}}(\theta)$ for $\theta>2$.
At $\theta=2$ the two formulas give Krivine's bound \cite{Krivine}.
The classical real Grothendieck constant is strictly smaller than that
bound \cite{BMMN}.

\begin{proposition}\label{thm:graph-clipping}
Let $\phi(t)=(2\pi)^{-\frac{1}{2}}e^{-\frac{t^{2}}{2}}$ and
$\displaystyle \Phi(t)=\int_{-\infty}^{t}\phi(s)\,ds$. Set
$T=\Phi^{-1}(1-\frac{1}{2\theta})$. Then
\begin{align*}
 \kappa(\mathcal{G})\leq B_{\mathrm{clip}}(\theta):=
 \frac{1}{(\theta-1)\bigl(\frac{2\phi(T)}{T}-\frac{1}{\theta}\bigr)}.
\end{align*}
As $\theta\to\infty$, this upper bound equals
$2\log\theta-\log\log\theta+2-\log\pi+o(1)$.
\end{proposition}

\begin{proof}
Fix nonzero real weights $w$, and let $(x_{u})$ attain
$\mathscr{V}_{\mathcal{G}}(w)$. Let $g$ be standard Gaussian in their span
and let $Z_{u}=\langle g,x_{u}\rangle$. Each $Z_{u}$ is standard normal,
and $\mathbb{E}(Z_{u}Z_{v})=\langle x_{u},x_{v}\rangle$.
For a measurable function $f:\mathbb{R}\to[-1,1]$, choose signs
independently conditional on $g$, with conditional means $f(Z_{u})$.
Since the graph has no loops,
\begin{align*}
\mathscr{I}_{\mathcal{G}}(w)
\geq\sum_{uv\in E}w_{uv}\mathbb{E}[f(Z_{u})f(Z_{v})].
\end{align*}
Let $Z$ be standard normal and set
\begin{align*}
a=\mathbb{E}[Zf(Z)],\qquad
b=\mathbb{E}[f(Z)^{2}]-a^{2}\geq0,\qquad
R_{u}=f(Z_{u})-aZ_{u}.
\end{align*}
For any vertex $v$, Gaussian regression gives that
\begin{align*}
\mathbb{E}[f(Z_{u})Z_{v}]
=\langle x_{u},x_{v}\rangle\mathbb{E}[Zf(Z)]
=a\mathbb{E}[Z_{u}Z_{v}],
\end{align*}
and
\begin{align*}
\mathbb{E}[R_{u}Z_{v}]=0,\qquad\mathbb{E}[R_{u}^{2}]=b.
\end{align*}
When $b>0$, the functions $\frac{R_{u}}{\sqrt{b}}$ are unit vectors
in the real Hilbert space $L^{2}$ of the Gaussian probability space.
Therefore \eqref{eq:graph-asymmetry} implies that
\begin{align*}
\sum_{uv\in E}w_{uv}\mathbb{E}[R_{u}R_{v}]
\geq-b\mathscr{V}_{\mathcal{G}}(-w)
\geq-b(\theta-1)\mathscr{V}_{\mathcal{G}}(w).
\end{align*}
For $b=0$ the same estimate holds because all residuals vanish in $L^{2}$.
The cross terms vanish by the regression calculation, so in either case
\begin{align*}
\mathscr{I}_{\mathcal{G}}(w)
\geq\bigl(a^{2}-(\theta-1)b\bigr)\mathscr{V}_{\mathcal{G}}(w)
=\bigl(\theta a^{2}-(\theta-1)\mathbb{E}[f(Z)^{2}]\bigr)\mathscr{V}_{\mathcal{G}}(w).
\end{align*}

Now let $\displaystyle T=\Phi^{-1}(1-\frac{1}{2\theta})>0$ and choose
$\displaystyle f(z)=\max\{-1,\min\{1,\frac{z}{T}\}\}$.
The function is Lipschitz, with derivative
$\displaystyle \frac{1}{T}\mathbf{1}_{(-T,T)}$ almost everywhere. 
Gaussian integration by parts gives that
\begin{align*}
p=\mathbb{P}(|Z|\leq T)=1-\frac{1}{\theta},\quad
a=\int_{\mathbb{R}}f'(z)\phi(z)\,dz=\frac{p}{T},
\end{align*}
and
\begin{align*}
\mathbb{E}[Z^{2}\mathbf{1}_{\{|Z|\leq T\}}]=p-2T\phi(T),\quad
\mathbb{E}[f(Z)^{2}]=\frac{p-2T\phi(T)}{T^{2}}+1-p.
\end{align*}
Using $\theta p=\theta-1$, we obtain the exact cancellation
\begin{align*}
\theta a^{2}-(\theta-1)\mathbb{E}[f(Z)^{2}]
&=\frac{\theta p^{2}-(\theta-1)p}{T^{2}}
+\frac{2(\theta-1)\phi(T)}{T}-(\theta-1)(1-p)\\
&=(\theta-1)\left(\frac{2\phi(T)}{T}-\frac{1}{\theta}\right).
\end{align*}
This coefficient is strictly positive. 
Indeed, since $\displaystyle \int_{T}^{\infty}z\phi(z)\,dz=\phi(T)$, one has
\begin{align*}
\frac{\phi(T)}{T}
>\int_{T}^{\infty}\phi(z)\,dz
=\frac{1}{2\theta}.
\end{align*}
Dividing the preceding lower bound for $\mathscr{I}_{\mathcal{G}}(w)$
by this coefficient proves the finite upper estimate.

It remains to justify the constant term in the asymptotic expansion.
Repeated integration by parts in the Gaussian tail gives that
\begin{align*}
1-\Phi(T)
=\frac{\phi(T)}{T}
\left(1-\frac{1}{T^{2}}+\frac{3}{T^{4}}+O(T^{-6})\right).
\end{align*}
Taking logarithms of $1-\Phi(T)=\frac{1}{2\theta}$ yields that
\begin{align*}
2\log(2\theta)=T^{2}+2\log T+\log(2\pi)+O(T^{-2}),
\end{align*}
and
\begin{align*}
T^{2}=2\log\theta-\log\log\theta-\log\pi+o(1).
\end{align*}
The second equality follows first from $T^{2}\sim2\log\theta$,
and then by substituting
$2\log T=\log(2\log\theta)+o(1)$ into the first equality.
Inverting the tail expansion also gives that
\begin{align*}
\frac{\phi(T)}{T(1-\Phi(T))}-1=\frac{1}{T^{2}}-\frac{2}{T^{4}}+O(T^{-6}),
\end{align*}
and
\begin{align*}
B_{\mathrm{clip}}(\theta)
=\frac{1}{(1-\frac{1}{\theta})\left(\frac{\phi(T)}{T(1-\Phi(T))}-1\right)}
&=T^{2}+2+O(T^{-2})+O\left(\frac{T^{2}}{\theta}\right)\\
&=2\log\theta-\log\log\theta+2-\log\pi+o(1).
\end{align*}
The proof is complete.
\end{proof}

\subsection{Complex phase and clipping bounds}

The complex estimates use Hermitian edge matrices and the constant
$\kappa_{\mathbb{C}}(\mathcal{G})$ defined in the preliminaries. For
$z\in\mathbb{C}$, define
\begin{align*}
 \operatorname{ph}(z)=
 \begin{cases}
  \frac{z}{|z|},&z\ne0,\\
  1,&z=0.
 \end{cases}
\end{align*}

\begin{proposition}\label{thm:complex-graph-phase}
Let $\beta_{\theta}\in(0,1)$ be determined by
$\frac{4\theta}{\pi}\beta_{\theta}-(\theta-1)h^{-1}(\beta_{\theta})=1.$
Then
\begin{align*}
 \kappa_{\mathbb{C}}(\mathcal{G})
 \leq\frac{1}{\beta_{\theta}}.
\end{align*}
The defining equation has a unique solution, and
\begin{align*}
 \beta_{\theta}
 =\frac{\pi}{2}\theta^{-\frac{1}{3}}(1+o(1))
 \qquad(\theta\to\infty).
\end{align*}
For $\theta=2$, the bound is Haagerup's complex Grothendieck bound
$\beta_{2}^{-1}=1.4049091327\ldots$.
\end{proposition}

\begin{proof}
Define the radial map $H$ on the closed unit disc by
\begin{align*}
 H(0)=0,\qquad H(z)=\frac{z}{|z|}h(|z|)\quad(z\ne0).
\end{align*}
Haagerup proved that if $U,V$ are jointly proper standard complex
Gaussians with $\mathbb{E}(U\overline{V})=w$, then
\begin{align*}
 \mathbb{E}\bigl(\operatorname{ph}(U)
 \overline{\operatorname{ph}(V)}\bigr)=H(w),
\end{align*}
and that the inverse map has the absolutely convergent expansion
\cite{Haagerup}
\begin{align*}
 H^{-1}(z)
 =\sum_{k\geq0}b_{2k+1}z^{k+1}\overline{z}^{k},
 \qquad |z|\leq1,
\end{align*}
where
\begin{align*}
 b_{1}=\frac{4}{\pi},\qquad
 b_{2k+1}\leq0\quad(k\geq1).
\end{align*}
In particular,
\begin{align*}
 h^{-1}(r)=\sum_{k\geq0}b_{2k+1}r^{2k+1},
 \qquad 0\leq r\leq1.
\end{align*}

The function
\begin{align*}
 F_{\theta}(r)
 =\frac{4\theta}{\pi}r-(\theta-1)h^{-1}(r)
 =\frac{4}{\pi}r+(\theta-1)\sum_{k\geq1}(-b_{2k+1})r^{2k+1}
\end{align*}
is strictly increasing on $[0,1]$. Moreover,
\begin{align*}
 F_{\theta}(0)=0,\qquad
 F_{\theta}(1)=\frac{4\theta}{\pi}-(\theta-1)>1.
\end{align*}
This proves the existence and uniqueness of $\beta_{\theta}$.

Let $(q_{u})_{u\in V}$ be a strict vector coloring, regarded in a
complex Hilbert space, so that
\begin{align*}
 \|q_{u}\|=1,\qquad
 \langle q_{u},q_{v}\rangle=-\frac{1}{\theta-1}
 \quad(uv\in E).
\end{align*}
Fix a complex unit-vector assignment $(x_{u})_{u\in V}$. In an
orthogonal direct sum of complex tensor spaces, define
\begin{align*}
 y_{u}=\sqrt{b_{1}\beta_{\theta}}\,x_{u}\mathbin{\oplus}
 \bigoplus_{k\geq1}\sqrt{(\theta-1)(-b_{2k+1})\beta_{\theta}^{2k+1}}\,q_{u}\otimes x_{u}^{\otimes(k+1)}\otimes\overline{x_{u}}^{\otimes k}.
\end{align*}
The defining equation for $\beta_{\theta}$ gives that
\begin{align*}
 \|y_{u}\|^{2}
 =b_{1}\beta_{\theta}+(\theta-1)\sum_{k\geq1}(-b_{2k+1})\beta_{\theta}^{2k+1}
 =\frac{4\theta}{\pi}\beta_{\theta}-(\theta-1)h^{-1}(\beta_{\theta})=1.
\end{align*}
For every edge $uv$, the tensor-product inner-product identity yields that
\begin{align*}
 \langle y_{u},y_{v}\rangle
 =H^{-1}\!\left(
 \beta_{\theta}\langle x_{u},x_{v}\rangle
 \right).
\end{align*}
Apply proper complex Gaussian phase rounding to the finite-dimensional
span of the vectors $y_{u}$. It produces unit phases $\zeta_{u}$ such
that, for every edge,
\begin{align*}
 \mathbb{E}(\zeta_{u}\overline{\zeta_{v}})
 =H(\langle y_{u},y_{v}\rangle)
 =\beta_{\theta}\langle x_{u},x_{v}\rangle.
\end{align*}
Choose $(x_{u})$ to realize an optimal correlation matrix $X$ for a
nonzero Hermitian edge matrix $A$, with $X_{uv}=\langle x_{u},x_{v}\rangle.$
Since the scalar maximum dominates the expectation of the rounded
objective and $A$ has zero diagonal,
\begin{align*}
 \mathbb{E}(\zeta^{*}A\zeta)
 =\sum_{u,v\in V}A_{uv}\mathbb{E}(\overline{\zeta_{u}}\zeta_{v})
 =\beta_{\theta}\sum_{u,v\in V}A_{uv}\langle x_{v},x_{u}\rangle
 =\beta_{\theta}\operatorname{tr}(AX).
\end{align*}
Therefore
\begin{align*}
 \mathscr{I}_{\mathcal{G}}^{\mathbb{C}}(A)
 \geq\beta_{\theta}
 \mathscr{V}_{\mathcal{G}}^{\mathbb{C}}(A).
\end{align*}
Taking the supremum over $A$ proves the upper bound.

Finally, Haagerup's expansion begins with $h^{-1}(r)=\frac{4}{\pi}r-\frac{8}{\pi^{3}}r^{3}+O(r^{7}).$
Substitution in the defining equation shows first that
$\beta_{\theta}\to0$ and then that
\begin{align*}
 \frac{8\theta}{\pi^{3}}\beta_{\theta}^{3}=1+o(1).
\end{align*}
This is equivalent to the asserted asymptotic formula.
\end{proof}

\begin{proposition}\label{thm:complex-graph-clipping}
Let $J(T)=\int_{T}^{\infty}e^{-s^{2}}\,ds$, and let
$T_{\theta}^{\mathbb{C}}$ be determined by
\eqref{eq:complex-clipping-threshold}. Then
\begin{align*}
 \kappa_{\mathbb{C}}(\mathcal{G})
 \leq B_{\mathrm{clip},\mathbb{C}}(\theta)
 =\frac{T_{\theta}^{\mathbb{C}}}
 {(\theta-1)J(T_{\theta}^{\mathbb{C}})}.
\end{align*}
Moreover,
\begin{align*}
 B_{\mathrm{clip},\mathbb{C}}(\theta)
 =\log\theta+1-\log2+o(1)
 \qquad(\theta\to\infty).
\end{align*}
\end{proposition}

\begin{proof}
Let $A$ be a nonzero Hermitian matrix supported on the edges of
$\mathcal{G}$, and let $X$ be a correlation matrix attaining
$\mathscr{V}_{\mathcal{G}}^{\mathbb{C}}(A)=\operatorname{tr}(AX)$.
Tensoring a complex correlation matrix with a strict real vector
coloring shows that
\begin{align}
 \mathscr{V}_{\mathcal{G}}^{\mathbb{C}}(-A)
 \leq(\theta-1)
 \mathscr{V}_{\mathcal{G}}^{\mathbb{C}}(A).
 \label{eq:complex-graph-asymmetry}
\end{align}
Indeed, on the edges the tensor product multiplies every entry of the
original correlation matrix by $-\frac{1}{\theta-1}$. If $Y$ is an
optimizer for $\mathscr{V}_{\mathcal{G}}^{\mathbb{C}}(-A)$ and $Q$ is
the Gram matrix of the strict vector coloring, then $Q\circ Y$ is a
correlation matrix and
\begin{align*}
 \operatorname{tr}(A(Q\circ Y))
 =\frac{1}{\theta-1}
  \mathscr{V}_{\mathcal{G}}^{\mathbb{C}}(-A).
\end{align*}
Maximizing the left-hand side gives
\eqref{eq:complex-graph-asymmetry}.

Let $(Z_{u})_{u\in V}$ be a centered proper complex Gaussian vector
with covariance matrix $X$, normalized by
\begin{align*}
 \mathbb{E}(Z_{u}\overline{Z_{v}})=X_{uv},\qquad X_{uu}=1.
\end{align*}
A standard coordinate $Z$ has density $\frac{1}{\pi}e^{-|z|^{2}}$ on
$\mathbb{C}$. For a rotation-equivariant measurable function
$f:\mathbb{C}\to\overline{\mathbb{D}}$, choose unit phases $\zeta_{u}$
independently conditional on $(Z_{u})$ so that
\begin{align*}
 \mathbb{E}(\zeta_{u}\mid (Z_{v})_{v\in V})=f(Z_{u}).
\end{align*}
Such a phase exists because every point of the closed unit disc is a
convex combination of two antipodal unit phases.

Define
\begin{align*}
 a=\mathbb{E}\bigl(f(Z)\overline{Z}\bigr),\quad b=\mathbb{E}(|f(Z)|^{2})-a^{2}
 \quad\mbox{and}\quad R_{u}=f(Z_{u})-aZ_{u}.
\end{align*}
For the functions below, $a$ is real and nonnegative. For example,
complex Gaussian regression gives that
\begin{align*}
 \mathbb{E}(f(Z_{u})\overline{Z_{v}})
 =X_{uv}\mathbb{E}(f(Z)\overline{Z})=aX_{uv}.
\end{align*}
Consequently
\begin{align*}
 \mathbb{E}(R_{u}\overline{Z_{v}})
 =\mathbb{E}(Z_{u}\overline{R_{v}})=0,
 \qquad
 \mathbb{E}(|R_{u}|^{2})=b.
\end{align*}
If $b>0$, the matrix $\left(\frac{\mathbb{E}(R_{u}\overline{R_{v}})}{b}\right)_{u,v\in V}$
is a complex correlation matrix. If $b=0$, all the residuals vanish
in $L^{2}$. Hence \eqref{eq:complex-graph-asymmetry} and the vanishing
of the cross terms give that
\begin{align*}
 \mathbb{E}(\zeta^{*}A\zeta)
 =\operatorname{tr}\!\left(A\mathbb{E}(f(Z)f(Z)^{*})\right)
 =a^{2}\operatorname{tr}(AX)+\operatorname{tr}\!\left(A\mathbb{E}(RR^{*})\right).
\end{align*}
Here the conditional phase covariance may differ from
$\mathbb{E}(f(Z)f(Z)^{*})$ on the diagonal, but this does not affect
the objective because $A_{uu}=0$. It follows that
\begin{align}
 \mathscr{I}_{\mathcal{G}}^{\mathbb{C}}(A)
 \geq\left(
 \theta a^{2}-(\theta-1)\mathbb{E}(|f(Z)|^{2})
 \right)
 \mathscr{V}_{\mathcal{G}}^{\mathbb{C}}(A).
 \label{eq:complex-clipping-general}
\end{align}

For $T>0$, take
\begin{align*}
 f_{T}(z)=
 \begin{cases}
  \frac{z}{T},&|z|\leq T,\\
  \frac{z}{|z|},&|z|>T.
 \end{cases}
\end{align*}
Since $|Z|$ has density $2re^{-r^{2}}$ on $(0,\infty)$, direct
integration gives that
\begin{align*}
 a(T)=\frac{1-e^{-T^{2}}}{T}+J(T)\quad\mbox{and}\quad
 q(T):=\mathbb{E}(|f_{T}(Z)|^{2})=\frac{1-e^{-T^{2}}}{T^{2}}.
\end{align*}
The coefficient in \eqref{eq:complex-clipping-general} is
\begin{align*}
 C_{\theta}(T)=\theta a(T)^{2}-(\theta-1)q(T).
\end{align*}

The function
\begin{align*}
 \Psi(T)=e^{-T^{2}}-TJ(T)
\end{align*}
satisfies that
\begin{align*}
 \Psi(0)=1,\qquad
 \lim_{T\to\infty}\Psi(T)=0,\qquad
 \Psi'(T)=-Te^{-T^{2}}-J(T)<0.
\end{align*}
Thus \eqref{eq:complex-clipping-threshold} has a unique positive
solution. It is also the unique maximizer of $C_{\theta}$ within this
radial clipping family. Indeed,
\begin{align*}
 a'(T)=e^{-T^{2}}-\frac{1-e^{-T^{2}}}{T^{2}}<0,\quad
 q'(T)=\frac{2a'(T)}{T},\quad
 C_{\theta}'(T)=2a'(T)\left(\theta a(T)-\frac{\theta-1}{T}\right),
\end{align*}
where the strict inequality follows from
$e^{T^{2}}>1+T^{2}$ for $T>0$. Moreover,
\begin{align*}
 Ta(T)=1-e^{-T^{2}}+TJ(T).
\end{align*}
The factor in parentheses changes sign precisely at
$T=T_{\theta}^{\mathbb{C}}$.

Write $T=T_{\theta}^{\mathbb{C}}$. The threshold equation gives
$Ta(T)=1-\frac{1}{\theta}$. Therefore
\begin{align*}
 C_{\theta}(T)
 =\frac{\theta(1-\frac{1}{\theta})^{2}}{T^{2}}-\frac{(\theta-1)(1-e^{-T^{2}})}{T^{2}}
 &=\frac{\theta-1}{T^{2}}\left(e^{-T^{2}}-\frac{1}{\theta}\right)\\
 &=\frac{(\theta-1)J(T)}{T}>0.
\end{align*}
Using $f=f_{T}$ in \eqref{eq:complex-clipping-general} and dividing by
this coefficient proves the finite upper estimate.

Finally, repeated integration by parts gives that
\begin{align*}
 J(T)=\frac{e^{-T^{2}}}{2T}
 \left(1-\frac{1}{2T^{2}}+\frac{3}{4T^{4}}+O(T^{-6})\right).
\end{align*}
The threshold equation becomes that
\begin{align*}
 \frac{1}{\theta}
 =\frac{e^{-T^{2}}}{2}
 \left(1+\frac{1}{2T^{2}}-\frac{3}{4T^{4}}+O(T^{-6})\right),
\end{align*}
and hence
\begin{align*}
 T^{2}=\log\theta-\log2+o(1).
\end{align*}
Substituting the same expansion in the definition of
$B_{\mathrm{clip},\mathbb{C}}$ gives that
\begin{align*}
 B_{\mathrm{clip},\mathbb{C}}(\theta)
 =T^{2}+1+o(1)
 =\log\theta+1-\log2+o(1).
\end{align*}
\end{proof}

The sine estimate is smaller for the first five values in
Table~\ref{tab:graph-theta}. The clipped estimate has logarithmic growth,
matching the order of \cite{AMMN}, while
$c_{\theta}\sim(\frac{6}{\theta})^{\frac{1}{3}}$ as follows from the cubic term
in Proposition~\ref{thm:graph-sine}.
\begin{table}[htbp]
\centering
\begin{tabular}{rrrr}
\toprule
$\theta$&$B_{\mathrm{BOV}}(\theta)$&$\frac{\pi}{2c_{\theta}}$&$B_{\mathrm{clip}}(\theta)$\\
\midrule
2&1.782214&1.782214&2.261049\\
3&3.264251&1.925309&2.729313\\
4&4.797055&2.040855&3.089354\\
5&6.347512&2.139350&3.383676\\
10&14.166155&2.501830&4.373758\\
10000&15706.392498&19.161825&16.857025\\
\bottomrule
\end{tabular}
\caption{Upper-bound formulas for arbitrary real edge weights, rounded to six decimal places.}
\label{tab:graph-theta}
\end{table}

\begin{proof}[Proof of Theorem~\ref{thm:graph-clipping-all}]
We first verify the subgraph comparison at the level of both objectives.
Let $H=(V_{H},E_{H})$ be a subgraph of $\mathcal{G}=(V,E)$ and let
$w\in\mathbb{R}^{E_{H}}$. Extend $w$ to $\widetilde{w}\in\mathbb{R}^{E}$
by setting all other edge weights to zero. Restricting an assignment
from $V$ to $V_{H}$, or extending an assignment from $V_{H}$ arbitrarily,
shows that
\begin{align*}
\mathscr{I}_{\mathcal{G}}(\widetilde{w})&=\mathscr{I}_{H}(w),&
\mathscr{V}_{\mathcal{G}}(\widetilde{w})&=\mathscr{V}_{H}(w).
\end{align*}
Taking the supremum over nonzero $w$ gives $\kappa(H)\leq\kappa(\mathcal{G})$.
Since $K_{\omega(\mathcal{G})}$ is a subgraph of $\mathcal{G}$ and
$\mathcal{G}$ is a subgraph of $K_{|V|}$, we obtain
\begin{align*}
K_{\mathbb{R}}(\omega(\mathcal{G}))
\leq\kappa(\mathcal{G})\leq K_{\mathbb{R}}(|V|).
\end{align*}
Propositions~\ref{thm:graph-sine} and~\ref{thm:graph-clipping} give the
two bounds in terms of $\theta$ and the expansion of $B_{\mathrm{clip}}$.
The same restriction and zero-extension argument applies to Hermitian
edge matrices and gives that
\begin{align*}
 K_{\mathbb{C}}(\omega(\mathcal{G}))
 \leq\kappa_{\mathbb{C}}(\mathcal{G})
 \leq K_{\mathbb{C}}(|V|).
\end{align*}
Propositions~\ref{thm:complex-graph-phase}
and~\ref{thm:complex-graph-clipping} give the two complex bounds in
terms of $\theta$, together with their asymptotic expansions.
\end{proof}

\subsection{Exact results for edge subdivisions}
\label{sec:subdivision}

Let $H$ be a finite simple graph with an edge and let $S_{L}H$ be the
graph obtained by replacing each edge by a path of $L$ edges.
Different paths have disjoint internal vertices. For a $K_{5}$-minor-free
base graph with girth $g<\infty$, the resulting graph is $K_{5}$-minor-free
and has girth $Lg$. Laurent and Varvitsiotis' theorem \cite[Theorem~3.4]{LV}
then gives $\displaystyle \kappa(S_{L}H)=\frac{Lg}{Lg-2}\cos(\frac{\pi}{Lg})$.
For a general base graph we first optimize along each path with its
two endpoints fixed.

\paragraph{Optimizing the interior of a path.}
Consider a path with vertices $v_{0},\ldots,v_{k}$ and edge weights
$a_{1},\ldots,a_{k}$, where $k\geq2$. Let
\begin{align*}
 W=\sum_{j=1}^{k}|a_{j}|,\qquad
 b=\min_{1\leq j\leq k}|a_{j}|,\qquad
 \sigma=\prod_{j=1}^{k}\operatorname{sgn}(a_{j}),
\end{align*}
with an arbitrary choice of sign when $a_{j}=0$. Multiplying the
assignment at $v_{j}$ by $\prod_{i=1}^{j}\operatorname{sgn}(a_{i})$
makes every edge weight nonnegative and changes the final endpoint
assignment by the factor $\sigma$. With endpoint signs $s,t$, the
product of all desired edge sign products is $\sigma$, whereas the
product of the actual edge sign products telescopes to $st$. Thus all
preferences can be satisfied if $st=\sigma$. Otherwise an odd number
must fail, and the smallest possible loss is $2b$, obtained by failing
only a lightest edge. Consequently the scalar optimum is
\begin{align}
 W-2b\,\mathbf{1}_{\{st\neq\sigma\}}.
 \label{eq:path-sign-opt}
\end{align}

For unit endpoint vectors $u,v$, let
$\alpha=\arccos(\sigma\langle u,v\rangle)\in[0,\pi]$.
If all magnitudes equal $b$, the vector optimum is
\begin{align}
 kb\cos\left(\frac{\alpha}{k}\right).
 \label{eq:path-vector-opt}
\end{align}
To prove this, let $\alpha_{1},\ldots,\alpha_{k}\in[0,\pi]$
be the successive angles after the preceding sign change. The
spherical triangle inequality gives $\sum_{j=1}^{k}\alpha_{j}\geq\alpha$.
Choose $0\leq\beta_{j}\leq\alpha_{j}$ with
$\sum_{j=1}^{k}\beta_{j}=\alpha$. Since cosine decreases on
$[0,\pi]$, it suffices to maximize $\sum_{j=1}^{k}\cos\beta_{j}$
on this simplex. For any two entries, whose sum is at most $\pi$,
\begin{align*}
 \cos\beta_{i}+\cos\beta_{j}
 =2\cos\left(\frac{\beta_{i}+\beta_{j}}{2}\right)\cos\left(\frac{\beta_{i}-\beta_{j}}{2}\right)
 \leq2\cos\left(\frac{\beta_{i}+\beta_{j}}{2}\right).
\end{align*}
Among the maximizing lists, select one minimizing $\displaystyle \sum_{j=1}^{k}\beta_{j}^{2}$. 
Averaging an unequal pair cannot decrease the objective and strictly decreases this secondary quantity. 
Hence all entries equal $\displaystyle \frac{\alpha}{k}$.
Equally spaced vectors on a great-circle arc between the prescribed endpoints attain the bound. 
An additional orthogonal direction may be used when the endpoints are antipodal. Once all base vectors are fixed, the optimal interpolations can be realized simultaneously. 
Each new vector belongs to just one path, and any additional orthogonal
directions may be chosen in a common enlarged space.

For unequal magnitudes write $|a_{j}|=b+d_{j}$, where $d_{j}\geq0$.
Each extra term contributes at most $d_{j}$ to any vector objective.
Therefore the vector optimum at fixed endpoints is at most
\begin{align*}
 \sum_{j=1}^{k}d_{j}+kb\cos\left(\frac{\alpha}{k}\right)
 =W-kb+kb\cos\left(\frac{\alpha}{k}\right).
\end{align*}
Equation~\eqref{eq:path-sign-opt} shows that the scalar optimum
increases by exactly $W-kb$ for every endpoint assignment.
For a collection of internally disjoint paths, let $D$ be the sum
of these excesses and let $I,V$ be the scalar and vector maxima
after replacing every magnitude on a path by its minimum. The
original maxima therefore satisfy that
\begin{align*}
 I_{\mathrm{original}}=I+D,\qquad
 V_{\mathrm{original}}\leq V+D.
\end{align*}
If the reduced weighting is nonzero, then $V\geq I>0$, and
\begin{align*}
 \frac{V+D}{I+D}\leq\frac{V}{I},
\end{align*}
because $D(V-I)\geq0$. If the reduced weighting is zero, every
replacement path has a missing support edge. Every cycle in a
subdivision would have to traverse complete replacement paths, so
the remaining support is a forest. Its edge preferences are all
satisfied by choosing signs successively from a root in each
component, and its ratio is one for nonzero original weights.

\begin{theorem}\label{thm:uniform-subdivision}
If each edge of $H$ is replaced by an internally disjoint path of length
at least $L\geq2$, then the resulting graph $\mathcal{G}$ satisfies that
\begin{align*} \kappa(\mathcal{G})\leq \frac{L}{L-1}\cos\!\left(\frac{\pi}{2L}\right).
\end{align*}
The supremum over finite simple base graphs with every path of length
exactly $L$ equals this bound.
\end{theorem}

\begin{proof}
The preceding reduction permits constant magnitude $b_{e}$ along
the path replacing each base edge $e$. Let its length be
$k_{e}\geq L$ and its sign product be $\sigma_{e}$. Define
\begin{align*}
 W=\sum_{e}k_{e}b_{e}>0,\quad\mbox{and}\quad
 F=\min_{\varepsilon\in\{-1,1\}^{V(H)}}\sum_{e=uv}b_{e}\mathbf{1}_{\{\varepsilon_{u}\varepsilon_{v}\neq\sigma_{e}\}}.
\end{align*}
The scalar optimum is $W-2F$. Independent fair endpoint signs
violate each edge preference with probability $\frac{1}{2}$, so
\begin{align*}
 0\leq2F\leq\sum_{e}b_{e}\leq\frac{W}{L}.
\end{align*}
For maximizing endpoint vectors, set
$\alpha_{e}=\arccos(\sigma_{e}\langle x_{u},x_{v}\rangle)$.
Rounding all endpoint vectors by a common Gaussian hyperplane
\cite{GW} violates edge $e$ with probability
$\frac{\alpha_{e}}{\pi}$. Its expected violated weight is at
least the minimum $F$, and hence
\begin{align*}
 \sum_{e}b_{e}\alpha_{e}\geq\pi F.
\end{align*}
Set $\displaystyle \rho_{e}=\frac{k_{e}b_{e}}{W}$, ignoring zero-weight paths.
Then $\displaystyle \sum_{e}\rho_{e}=1$ and
$\displaystyle \frac{\alpha_{e}}{k_{e}}\in[0,\frac{\pi}{2}]$. 
Concavity of cosine on this interval and \eqref{eq:path-vector-opt} give that
\begin{align*}
 V=W\sum_{e}\rho_{e}\cos\left(\frac{\alpha_{e}}{k_{e}}\right)
 \leq W\cos\left(\sum_{e}\rho_{e}\frac{\alpha_{e}}{k_{e}}\right)
 =W\cos\left(\frac{\sum_{e}b_{e}\alpha_{e}}{W}\right)
 \leq W\cos\left(\frac{\pi F}{W}\right).
\end{align*}
For $\displaystyle f(s)=\frac{\cos(\frac{\pi s}{2})}{1-s}$ and
$\displaystyle y=\frac{\pi(1-s)}{2}$, direct differentiation gives that
\begin{align*}
 f'(s)=\frac{\sin y-y\cos y}{(1-s)^{2}},\qquad
 \sin y-y\cos y=\int_{0}^{y}t\sin t\,dt>0.
\end{align*}
Consequently
\begin{align*}
 \frac{V}{W-2F}
 &\leq f\left(\frac{2F}{W}\right)
 \leq f\left(\frac{1}{L}\right)
 =\frac{L}{L-1}\cos\left(\frac{\pi}{2L}\right).
\end{align*}

For sharpness take $H=K_{n}$, path lengths $L$, magnitudes one, and negative sign product on every path. Orthogonal endpoint vectors have signed angle $\frac{\pi}{2}$ on each base edge and yield value
$L\binom{n}{2}\cos(\frac{\pi}{2L})$. 
The largest cut of $K_{n}$ has $\lfloor\frac{n^{2}}{4}\rfloor$ edges. 
Therefore the scalar optimum is
\begin{align*}
 L\binom{n}{2}-2\left(\binom{n}{2}-\left\lfloor\frac{n^{2}}{4}\right\rfloor\right)
=(L-2)\binom{n}{2}+2\left\lfloor\frac{n^{2}}{4}\right\rfloor
=(L-1)\binom{n}{2}+\left\lfloor\frac{n}{2}\right\rfloor.
\end{align*}
The quotient of the displayed vector value and this scalar optimum tends to the claimed uniform constant as $n\to\infty$.
\end{proof}

\begin{theorem}\label{thm:all-subdiv-k5}
For every integer $L\geq2$, we have
\begin{align*} \kappa(S_{L}K_{5})=\frac{5L}{5L-4}
                 \cos\!\left(\frac{\arccos(\frac{1}{4})}{L}\right).
\end{align*}
Unit magnitudes and negative sign product on each of the ten paths
attain the maximum.
\end{theorem}

\begin{proof}
Use constant magnitudes on each replacement path, as justified above.
Let $w_{ij}$ be that magnitude multiplied by the path sign product,
and let
\begin{align*}
 P=\operatorname{conv}\{(s_{i}s_{j})_{i<j}:s_{i}\in\{-1,1\}\}\subset\mathbb{R}^{10},
\end{align*}
and
\begin{align*}
 h_{P}(w)=\max_{p\in P}\langle w,p\rangle,\qquad
 f_{L}(t)=\cos\left(\frac{\arccos t}{L}\right).
\end{align*}
The two optima on the subdivision are exactly
\begin{align}
 I_{L}(w)&=(L-1)\|w\|_{1}+h_{P}(w),
 \label{eq:k5-subdivision-scalar}
\end{align}
and
\begin{align}
 V_{L}(w)&=L\max_{\|u_{i}\|=1}\sum_{i<j}|w_{ij}|
 f_{L}\bigl(\operatorname{sgn}(w_{ij})\langle u_{i},u_{j}\rangle\bigr).
 \label{eq:k5-subdivision-vector}
\end{align}
Indeed, the scalar contribution of one path is
$(L-1)|w_{ij}|+w_{ij}s_{i}s_{j}$, and the vector formula is
\eqref{eq:path-vector-opt}. A zero coefficient contributes zero.

For fixed endpoint vectors, each summand of
\eqref{eq:k5-subdivision-vector} is linear on each half-line in
$w_{ij}$. Its left slope is $-Lf_{L}(-\langle u_{i},u_{j}\rangle)
\leq0$ and its right slope is $Lf_{L}(\langle u_{i},u_{j}\rangle)
\geq0$. Thus it is convex, and so is $V_{L}$ after maximization.
Both objectives are positively homogeneous. The uniform average of
the sign correlation vectors is zero, giving $h_{P}(w)\geq0$ and
\begin{align*}
 I_{L}(w)\geq(L-1)\|w\|_{1}.
\end{align*}
Consequently
\begin{align*}
 \sup_{w\neq0}\frac{V_{L}(w)}{I_{L}(w)}
 =\max_{w\in D}V_{L}(w),\qquad
 D=\{w:I_{L}(w)\leq1\}
   =\bigl(P+(L-1)[-1,1]^{10}\bigr)^{\circ}.
\end{align*}
Here $Q^{\circ}=\{w:\sup_{q\in Q}\langle w,q\rangle\leq 1\}$ denotes the
polar. The identity follows by adding the support functions of $P$ and
the scaled cube. The set $D$ is a compact polytope. Every point is a convex combination
of its vertices, so convexity implies that some vertex maximizes $V_{L}$.
Since the Minkowski sum contains the origin in its interior, vertices
of its polar correspond to its facet normals, scaled to have support
value one.

For a full-support normal $w$, the exposed cube face consists of the
single point $(\operatorname{sgn}(w_{ij}))_{i<j}$. The identity for
exposed faces of Minkowski sums therefore implies that
\begin{align*}
 F_{P+(L-1)[-1,1]^{10}}(w)
 =F_{P}(w)+(L-1)(\operatorname{sgn}(w_{ij}))_{i<j}.
\end{align*}
Hence a full-support facet normal of the sum must be a full-support
facet normal of $P$. The facet classification of the five-vertex cut
polytope consists of triangle and pentagonal inequalities, up to
switching and permutation \cite[Section~30.6, pp.~503--504]{DL}. Only the pentagonal
class has full support. In cut coordinates its normal has entries
$d_{i}d_{j}$ with $d=(1,1,1,-1,-1)$. Since cut coordinates equal
$\frac{1-s_{i}s_{j}}{2}$, its correlation normal is proportional to
$-d_{i}d_{j}$. Switching vertex $i$ by $d_{i}$ transforms it into
$w_{ij}=-1$ for every $i<j$. Switching preserves both objectives in
\eqref{eq:k5-subdivision-scalar}--\eqref{eq:k5-subdivision-vector}.

If a maximizing vertex has proper support, the supported base edges lie in
$K_{5}$ with one edge deleted. To draw this graph on the sphere,
place one vertex on either side of a triangle and join it to all three
vertices of the triangle on its own side. Subdividing the
supported edges preserves planarity. If cycles exist, their lengths
are at least $3L$. Laurent and Varvitsiotis' formula for
$K_{5}$-minor-free graphs \cite[Theorems~3.3--3.4]{LV} therefore bounds
the ratio by
\begin{align}
 \frac{3L}{3L-2}\cos\left(\frac{\pi}{3L}\right).
 \label{eq:k5-proper-support-bound}
\end{align}
To justify monotonicity in the girth $g$, write the formula as
$f(\frac{2}{g})$, where
$f(s)=\frac{\cos(\frac{\pi s}{2})}{1-s}$ is increasing by the
derivative calculation in the preceding proof. A subdivided triangle
attains \eqref{eq:k5-proper-support-bound}. Forests have ratio one.

It remains to evaluate the full-support representative. For signs,
\begin{align*}
 -\sum_{i<j}s_{i}s_{j}
 =\frac{5-(\sum_{i=1}^{5}s_{i})^{2}}{2}\leq2,
\end{align*}
with equality when the sum of the five signs is $1$ or $-1$.
Thus $I_{L}(-\mathbf{1})=10(L-1)+2$.
For $t=\cos s$, $0<s<\pi$,
\begin{align*}
 f_{L}'(t)=\frac{\sin(\frac{s}{L})}{L\sin s}>0,\quad
 \frac{d}{ds}\left(\frac{\sin(\frac{s}{L})}{\sin s}\right)
 =\frac{\frac{1}{L}\cos(\frac{s}{L})\sin s-\sin(\frac{s}{L})\cos s}{\sin^{2}s}.
\end{align*}
The numerator vanishes at zero and has derivative
$\displaystyle (1-L^{-2})\sin(\frac{s}{L})\sin s>0$. 
Since
$\displaystyle \frac{ds}{dt}=-\frac{1}{\sin s}<0$, this proves $f_{L}''(t)<0$.
Continuity extends concavity to $[-1,1]$. 
Furthermore,
\begin{align*}
 \frac{1}{10}\sum_{i<j}-\langle u_{i},u_{j}\rangle
 =\frac{5-\|\sum_{i=1}^{5}u_{i}\|^{2}}{20}\leq\frac{1}{4}.
\end{align*}
Jensen's inequality and monotonicity of $f_{L}$ now give that
\begin{align*}
 V_{L}(-\mathbf{1})\leq10L f_{L}\left(\frac{1}{4}\right).
\end{align*}
A centered regular unit simplex in $\mathbb{R}^{4}$ satisfies
$\displaystyle \langle u_{i},u_{j}\rangle=-\frac{1}{4}$ for $i\neq j$ and
attains equality. The corresponding quotient is the asserted one.

It remains to compare this quotient with \eqref{eq:k5-proper-support-bound}.
Let $\displaystyle a=\frac{\pi}{3}$, $\displaystyle b=\arccos(\frac{1}{4})$, and
$\displaystyle x=\frac{1}{L}\in(0,\frac{1}{2}]$. 
The inequalities
\begin{align*}
 a<b<\frac{4}{3},\qquad
 b^{2}-a^{2}<\frac{31}{45}<\frac{2\sqrt{3}}{5}
\end{align*}
follow from
$\displaystyle \cos(\frac{4}{3})\leq1-\frac{(\frac{4}{3})^{2}}{2}
+\frac{(\frac{4}{3})^{4}}{24}
=\frac{59}{243}<\frac{1}{4}$
and $\displaystyle \pi^{2}>\frac{49}{5}$. Using $\sin t\leq t$, one has
\begin{align*}
 \cos(ax)-\cos(bx)
 =\int_{ax}^{bx}\sin t\,dt
 \leq\frac{(b^{2}-a^{2})x^{2}}{2}.
\end{align*}
Since $\displaystyle x(1-\frac{2x}{3})\leq\frac{1}{3}$ and
$\displaystyle \cos(ax)\geq\frac{\sqrt{3}}{2}$, we obtain
\begin{align*}
 \left(1-\frac{2x}{3}\right)(\cos(ax)-\cos(bx))
 <\frac{\sqrt{3}x}{15}
 \leq\frac{2x}{15}\cos(ax).
\end{align*}
Rearranging gives that
\begin{align*}
 \frac{\cos(bx)}{1-\frac{4x}{5}}
 >\frac{\cos(ax)}{1-\frac{2x}{3}},
\end{align*}
which is exactly the comparison of the two candidate quotients.
\end{proof}

In particular, all graphs $S_{2}H$ have constant at most $\sqrt{2}$, and
$\displaystyle \kappa(S_{2}K_{5})=\frac{5\sqrt{10}}{12}=1.31761569\ldots$. 
Its proper-support maximum is $\displaystyle \frac{3\sqrt{3}}{4}$, attained on $C_{6}$.

\section{Applications}

\subsection{Complete multipartite graphs and the extremal theta bound}
\label{sec:multipartite}
For $q,m\geq2$ let $H_{q,m}$ be the complete $q$-partite graph with
$m$ vertices in each part. A clique with one vertex in each part and
the coloring by parts give $\vartheta(\overline{H_{q,m}})=q$.
To determine the largest possible $\kappa$ at a given theta scale we
use the covering frame from Section~\ref{sec:graph-quantitative} in
every part. We keep track of the weights because their squared sum
controls the error under independent edge sampling.

\begin{proposition}\label{prop:multipartite}
For every sufficiently large integer $q$, set $m=\lceil q\log\log q\rceil$.
There are real edge weights $w$ on $H_{q,m}$ with $\mathscr{I}_{H_{q,m}}(w)\leq1$
and a unit-vector assignment whose score is at least
\begin{align*}
 2\log q-5\log\log q-O(1).
\end{align*}
With each edge counted once, the weights satisfy
$\displaystyle \sum_{e}|w_{e}|\leq Cq(\log q)^{3}$ and
$\displaystyle \sum_{e} w_{e}^{2}\leq\frac{C(\log q)^{2}}{q}$ for an absolute $C$.
\end{proposition}
\begin{proof}
Set $l=\log q$, $d=\lceil l^{2}\rceil$, $s=\lceil l^{2}\log l\rceil$ and
$h=(dl)^{-\frac{1}{2}}$. Choose $b>0$ by
$db^{2}=2l-5\log l-B$, where $B$ is
a sufficiently large absolute constant, and set $r=b-h$. We first select
an $m\times d$ real matrix $X$ with unit rows for which at least $s$
coordinates of $Xu$ have modulus at least $r$ for every unit $u$.
For a uniform random row and a fixed direction, integration of the
spherical coordinate density on $[b,b+h]$, as in the proof of
Proposition~\ref{thm:graph-quantitative-lower}, gives cap probability
$p_{b}\geq c l^{-\frac{1}{2}}e^{-\frac{db^{2}}{2}}$. The error in the exponent is bounded
since $dbh=O(1)$ and $d(b+h)^{4}=O(1)$. Thus
$\displaystyle mp_{b}\geq c'e^{\frac{B}{2}}l^{2}\log l$.
An $h$-net has logarithmic cardinality at most
$\displaystyle d\log(1+\frac{2}{h})=O(l^{2}\log l)$.
Taking $B$ large enough, the binomial tail bound and a union bound give
at least $s$ hits at every net point for some choice of the $m$ rows.
Passing to distance $h$ gives the claimed threshold $r$.
In particular $X^{\mathsf{T}}X\succeq sr^{2} I$.

Let $X^{+}=(X^{\mathsf{T}}X)^{-1}X^{\mathsf{T}}$ and set
\begin{align*}
 P=XX^{+},\qquad \beta=\frac{1+\sqrt{\frac{sq}{m}}}{sr^{2}},\qquad
 M=(X^{+})^{\mathsf{T}} X^{+}-\beta(I-P).
\end{align*}
For $y\in[-1,1]^{m}$ write $y=Xu+e$ with $u=X^{+}y$ and $e\perp\operatorname{ran}X$.
The $s$-hit property gives
$\displaystyle r\|u\|\leq1+\frac{\|e\|}{\sqrt{s}}$, including $u=0$.
Maximizing
$\displaystyle \frac{(1+\frac{v}{\sqrt{s}})^{2}}{r^{2}}-\beta v^{2}$
over $v\geq0$ gives that
\begin{align*}
 y^{\mathsf{T}}My\leq H:=\frac{\beta}{\beta r^{2}-\frac{1}{s}},
 \qquad M\succeq-\beta I.
\end{align*}
Index a vertex by its part $a$ and row $i$. For $a<a'$ assign weight
\begin{align*}
 w_{(a,i),(a',j)}=\frac{2M_{ij}}{q(q-1)D_{q}},\qquad
 D_{q}=\frac{qH+\beta m}{q-1}.
\end{align*}
For signs $y_{a}\in\{-1,1\}^{m}$ with mean $\displaystyle \bar y=q^{-1}\sum_{a} y_{a}$,
\begin{align*}
 \sum_{a\ne a'}y_{a}^{\mathsf{T}}My_{a'}=
 q^{2}\bar y^{\mathsf{T}}M\bar y-\sum_{a} y_{a}^{\mathsf{T}}My_{a}
 \leq q^{2} H+q\beta m.
\end{align*}
This proves the scalar bound. Assign row $x_{i}$ of $X$ to vertex $(a,i)$.
Because $X^{\mathsf{T}}MX=I_{d}$, its vector score equals
\begin{align*}
 \frac{d}{D_{q}}=\left(1-\frac{1}{q}\right)
      \frac{dr^{2}}{(1+\sqrt{\frac{m}{sq}})^{2}}.
\end{align*}
Here $dr^{2}=db^{2}-O(1)$ and
$\displaystyle \sqrt{\frac{m}{sq}}=O(\frac{1}{l})$.
This proves the required estimate on the score and gives $D_{q}\asymp l$.

For the norm bounds take the polar decomposition
$X=U(X^{\mathsf{T}}X)^{\frac{1}{2}}$.
Then $M=-\beta I+U[(X^{\mathsf{T}}X)^{-1}+\beta I]U^{\mathsf{T}}$.
The second term has rank at most $d$ and operator norm at most $\displaystyle \frac{1}{sr^{2}}+\beta$. 
The entrywise absolute sum of an $m\times m$ matrix
is at most $m$ times its Frobenius norm. Hence
\begin{align*}
 \sum_{i,j}|M_{ij}|\leq \beta m+m\sqrt d\big(\beta+\frac{1}{sr^{2}}\big),\quad
 \|M\|_{\mathrm{F}}^{2}\leq \beta^{2} m+\frac{d}{(sr^{2})^{2}}.
\end{align*}
The second line uses the orthogonal decomposition into the range of
$X$ and its complement. 
Since $\displaystyle r^{2}\asymp\frac{1}{l}$ and
$\displaystyle \beta=O(\frac{1}{\log l})$, the first bound is $O(ql)$ and the second
is $\displaystyle O(\frac{q}{\log l})$. 
Finally
$\displaystyle \sum_{e}|w_{e}|=D_{q}^{-1}\sum_{i,j}|M_{ij}|$ and
$\displaystyle \sum_{e} w_{e}^{2}=\frac{2\|M\|_{\mathrm{F}}^{2}}{q(q-1)D_{q}^{2}}$, as required.
\end{proof}

\begin{corollary}\label{cor:theta-envelope}
For real $t\geq2$, set
\begin{align*}
 E(t)=\sup\{\kappa(G):G\text{ finite simple with an edge},\quad
                  \vartheta(\overline G)\leq t\}.
\end{align*}
Then $\displaystyle\lim_{t\to\infty} \frac{E(t)}{\log t}=2$.
\end{corollary}
\begin{proof}
For the lower bound take $q=\lfloor t\rfloor$ in Proposition~\ref{prop:multipartite}.
For the upper bound use Theorem~\ref{thm:graph-clipping-all}. As a function
of $\theta\geq2$, $B_{\mathrm{clip}}(\theta)$ is continuous and satisfies
$B_{\mathrm{clip}}(\theta)=2\log\theta-\log\log\theta+O(1)$ for large $\theta$.
It is bounded on compact intervals. These facts give $E(t)\leq2\log t+O(1)$.
\end{proof}

\subsection{Random and pseudorandom graphs}\label{sec:random-spectral}
Alon and Berger proved logarithmic lower bounds for random graphs and
for regular graphs with small nontrivial eigenvalues
\cite[Propositions~1.1--1.2]{AB}. Their discrepancy argument transfers a
complete-graph weighting through a partition \cite[Theorem~1.3]{AB}. The
random-graph estimate uses the multipartite weighting of
Proposition~\ref{prop:multipartite}. The spectral estimate uses the
trace norm of a complete-graph optimizer in the semidefinite dual.
We use unordered edge weights for the random construction. 
In particular, for a weighting $a$ on $h$ vertices define
$\displaystyle \|a\|_{1}=\sum_{i<j}|a_{ij}|$ and
$\displaystyle \|a\|_{2}^{2}=\sum_{i<j}a_{ij}^{2}$, extending $a$ by zero off the edges.

\begin{theorem}\label{thm:random-spectral-coefficients}
\leavevmode
\begin{enumerate}
\item For each fixed $0<p<1$ there is a constant $C_{p}$ such that,
with probability tending to one as $N\to\infty$,
\begin{align*}
 \frac{2}{3}\log N-C_{p}\log\log N
 \leq \kappa(G(N,p))
 \leq \log N-\log\log N+C_{p} .
\end{align*}
\item Let $G$ be a $D$-regular simple graph on $N$ vertices with
$D>0$.
Set $J=N^{-1}\mathbf{1}\mathbf{1}^{\mathsf{T}}$,
$\displaystyle \lambda=\|A_{G}-DJ\|_{2\to2}$ and $R=\frac{D}{\lambda}$.
Uniformly as $R\to\infty$,
\begin{align*}
 \kappa(G)\geq \log R-O(\log\log R).
\end{align*}
\end{enumerate}
The coefficient one in the spectral lower bound is sharp.
\end{theorem}

\begin{proof}
For each sufficiently large $q$, take the weighting $a$ and the
unit vectors of Proposition~\ref{prop:multipartite}. Its $h$ vertices,
scalar scores, and specified vector score $V_{0}$ satisfy that
\begin{align*}
 h=q\lceil q\log\log q\rceil,\quad \mathscr{I}(a)\leq 1,\quad V_{0}\geq2\log q-5\log\log q-O(1),
\end{align*}
and
\begin{align*}
 \|a\|_{1}\leq Cq(\log q)^{3},\quad\|a\|_{2}^{2}\leq \frac{C(\log q)^{2}}{q}.
\end{align*}
For the random graph replace each vertex by a set of $b$ vertices.
Give each potential edge joining copies of $i$ and $j$ weight
$\displaystyle \frac{a_{ij}}{b^{2}}$. 
Every sign score of this weighted graph is
$\displaystyle \sum_{i<j}a_{ij}m_{i} m_{j}$, where $m_{i}\in[-1,1]$ is the average
sign in the $i$th set. Separate affinity bounds this by one.
Replicating the specified vectors gives score $V_{0}$.

Let $n_{0}=hb$. Retain the edges according to $G(n_{0},p)$ and divide
their weights by $p$. For a fixed sign assignment, or for the single
specified vector assignment, the difference between the new score
and its expectation is a sum of independent mean-zero random variables.
Their ranges have sum of squared lengths at most
$\displaystyle \frac{\|a\|_{2}^{2}}{p^{2}b^{2}}$, since each unordered pair $ij$ contributes
$b^{2}$ terms with range length at most $\displaystyle \frac{|a_{ij}|}{p b^{2}}$. 
Hoeffding's inequality \cite{Hoeffding} and a union bound over the $2^{n_{0}}$ sign assignments and
the one vector assignment show that, except with probability at most $2(2^{n_{0}}+1)e^{-2n_{0}}$, all these errors have magnitude at most $\delta=\frac{\|a\|_{2}\sqrt{n_{0}}}{pb}.$
Consequently the sampled weighting gives a ratio of at least $\displaystyle \frac{V_{0}-\delta}{1+\delta}$ whenever $V_{0}>\delta$.
Choose
\begin{align*}
 q=\left\lfloor\left(\frac{N}{(\log N)^{8}}\right)^{\frac{1}{3}}\right\rfloor,
 \qquad b=\lceil q(\log q)^{6}\rceil.
\end{align*}
For large $N$ we have $n_{0}\leq N$, $n_{0}\to\infty$ and
$\displaystyle \delta^{2}\leq \frac{C_{p}\log\log q}{(\log q)^{4}}$.
The first $n_{0}$ vertices of $G(N,p)$ induce a copy in distribution
of $G(n_{0},p)$. 
Thus the ratio is at least $2\log q-O_{p}(\log\log q)=\frac{2}{3}\log N-O_{p}(\log\log N)$ with probability tending to one. 
In this proof the subscript on $O_{p}$ denotes dependence on the fixed number $p$.
For the upper bound use subgraph monotonicity and
Proposition~\ref{thm:complete-graph-real-upper} to obtain
$\kappa(G)\leq K_{\mathbb{R}}(N)\leq\log N-\log\log N+O(1)$
for every graph on $N$ vertices. 
At fixed edge density the same orders of the two displayed terms also follow by combining the random-graph theta bound of \cite{Juhasz,CojaOghlan2005} with
Proposition~\ref{thm:graph-clipping}.

We now prove the spectral estimate. We use full symmetric matrices
in the scalar objective $z^{\mathsf{T}}Az$ and vector objective
$\operatorname{tr}(AG)$. The unordered edge weights are twice the
off-diagonal entries in this convention. The zero diagonal of $A_{G}$
gives $D\leq (N-1)\lambda$ by taking its trace, so $R\leq N-1$.
Set
\begin{align*}
 h=\left\lfloor \frac{R}{(\log R)^{2}}\right\rfloor,\qquad
 b=\left\lfloor \frac{N}{h}\right\rfloor,\qquad p_{0}=\frac{D}{N}.
\end{align*}
For large $R$, $h\geq2$ and $\displaystyle b\geq \frac{N}{2h}$. Choose disjoint sets
$B_{1},\ldots,B_{h}$ of $b$ vertices each.

Let $A$ be an optimal real, zero-diagonal, symmetric matrix for $K_{h}$,
scaled so that its vector maximum is one. Its scalar maximum is
$\displaystyle \frac{1}{K_{\mathbb{R}}(h)}$. Attainment follows by taking the maximum of
the continuous ratio on the unit Frobenius sphere, on which the
scalar maximum is positive. Denote the trace norm (sum of singular
values) by $\|\cdot\|_{*}$. 
The dual construction in
Lemma~\ref{lem:complete-graph-dual-reduction} gives
$A=D_{0}-B$, where $B\succeq0$ and $D_{0}=\operatorname{diag}(B)$
are positive semidefinite and have trace one. Thus $\|A\|_{*}\leq2$.

Set $\displaystyle \widetilde A_{uv}=\frac{a_{ij}}{p_{0} b^{2}}$ on the edges of $G$
joining $B_{i}$ and $B_{j}$ for $i\ne j$, where $a_{ij}=A_{ij}$.
Give all other entries weight zero. For a sign assignment let $H$
be the $N\times h$ matrix whose $i$th column equals the assigned
sign on $B_{i}$ and zero elsewhere. 
Write $\displaystyle m_{i}=b^{-1}\sum_{u} H_{ui}$. 
Then $H^{\mathsf{T}}H=bI$ and its signed score differs from $m^{\mathsf{T}}Am$ by
\begin{align*}
 \frac{1}{p_{0}b^{2}}\operatorname{tr}\!
       \big(AH^{\mathsf{T}}(A_{G}-DJ)H\big).
\end{align*}
Its absolute value is at most
\begin{align*}
 \delta=\frac{2\lambda b}{p_{0} b^{2}}
       =\frac{2N}{Rb}\leq\frac{4h}{R}
       \leq\frac{4}{(\log R)^{2}}.
\end{align*}
Indeed, $\|H^{\mathsf{T}}(A_{G}-DJ)H\|_{\mathrm{op}}\leq b\lambda$,
and the trace norm is dual to the operator norm. Separate affinity
gives $\displaystyle m^{\mathsf{T}}Am\leq \frac{1}{K_{\mathbb{R}}(h)}$.

For the vector score, let $G_{0}$ be an optimal Gram matrix for $A$.
Assign its $i$th vector throughout $B_{i}$. Write $S$ for the matrix
with columns $\mathbf{1}_{B_{i}}$. 
The score differs from
$\operatorname{tr}(A G_{0})=1$ by
$\frac{1}{p_{0} b^{2}}\operatorname{tr}\! \big((A\circ G_{0})S^{\mathsf{T}}(A_{G}-DJ)S\big),$
where $\circ$ denotes entrywise product. 
By the Schur product theorem,
$B\circ G_{0}$ and $D_{0}\circ G_{0}$ are positive semidefinite. 
Both have trace one since $G_{0}$ has unit diagonal. Hence
$\|A\circ G_{0}\|_{*}\leq2$, and $S^{\mathsf{T}}S=bI$ bounds this error by the same $\delta$.

With $K=K_{\mathbb{R}}(h)$ this gives that
\begin{align*}
 \kappa(G)\geq\frac{1-\delta}{K^{-1}+\delta}
   =K-\frac{K(K+1)\delta}{1+K\delta}.
\end{align*}
Proposition~\ref{thm:complete-graph-real-upper} gives that
$K=O(\log R)$, so the last correction is bounded. By
Proposition~\ref{thm:graph-quantitative-lower},
$K\geq\log h-O(\log\log h)=\log R-O(\log\log R)$.
Finally, $K_{N}$ has $D=N-1$, $\lambda=1$ and
$\displaystyle \frac{\kappa(K_{N})}{\log(N-1)}\to1$, proving sharpness of the coefficient.
\end{proof}

\begin{corollary}\label{cor:paley-coefficients}
Let $P_{N}$ be the Paley graph of prime-power order $N\equiv1\pmod4$.
As $N\to\infty$, we have
\begin{align*}
 \frac{1}{2}\log N-O(\log\log N)\leq\kappa(P_{N})
 \leq\log N-\log\log N+O(1).
\end{align*}
For square $N$, a subfield clique gives the same lower coefficient.
\end{corollary}
\begin{proof}
The standard Paley parameters give degree $\displaystyle \frac{N-1}{2}$ and nontrivial
adjacency eigenvalues $\displaystyle \frac{-1\pm\sqrt N}{2}$
\cite[Section~9.1]{BrouwerHaemers}. 
Thus $R=\sqrt N-1$, and
Theorem~\ref{thm:random-spectral-coefficients} proves the first lower bound. 
The graph is vertex-transitive and self-complementary, hence
$\vartheta(\overline{P_{N}})=\sqrt N$ by the vertex-transitive theta identity \cite{Lovasz}. Proposition~\ref{thm:graph-clipping} gives the upper bound. 
For $N=u^{2}$ the subfield $\mathbb{F}_{u}$ is a
clique. 
Indeed, if $g$ generates $\mathbb{F}_{u^{2}}^{\times}$, its
subgroup $\mathbb{F}_{u}^{\times}$ is generated by $g^{u+1}$, a square
since $u$ is odd. 
Subgraph monotonicity and
Proposition~\ref{thm:graph-quantitative-lower} applied at $u$ give the same lower coefficient directly.
\end{proof}

\begin{remark}\label{rem:srg-bounds}
For a primitive strongly regular graph with adjacency eigenvalues
$D>r>s$ and $s<0$, the same estimates apply with
$\displaystyle R=\frac{D}{\max\{|r|,|s|\}}$ and
$\displaystyle \vartheta(\overline G)=1-\frac{D}{s}$. 
For the theta identity,
$\displaystyle I-\frac{A_{G}}{s}\succeq0$ has unit diagonal, edge support off the diagonal,
and constant eigenvalue $\displaystyle 1-\frac{D}{s}$. For the reverse inequality use
the spectral projection $E_{s}$ of $A_{G}$ for $s$. 
Since
$\displaystyle E_{s}=\frac{rI-A_{G}+(D-r)J}{r-s}$, its diagonal is a fixed positive
value $d_{0}$, and its entries on edges have a common value $d_{1}$.
Taking diagonal entries in $A_{G}E_{s}=sE_{s}$ gives $Dd_{1}=sd_{0}$.
Thus $\displaystyle \frac{E_{s}}{d_{0}}$ is the Gram matrix of a strict vector coloring with
parameter $\displaystyle 1-\frac{D}{s}$. 
An additional lower bound for each of these graphs is $\kappa(K_{\omega(G)})$ by subgraph monotonicity.
\end{remark}

\section*{Declaration of generative AI use}

During the preparation of this work, the authors used generative AI
tools to improve the language and readability of the manuscript and
to assist with developing and checking mathematical arguments.
The authors reviewed and revised the AI-assisted content and verified
the mathematical statements and proofs.
The authors take full responsibility for the accuracy and integrity
of the manuscript.

\end{document}